\documentclass[11pt,a4paper]{article}
\usepackage[margin=26mm]{geometry}
\usepackage[T1]{fontenc}
\usepackage{amsmath,amsthm,mathtools}
\usepackage{newtxtext,newtxmath}
\usepackage{microtype}
\usepackage[unicode,hidelinks,bookmarksnumbered]{hyperref}
\hypersetup{pdfauthor={Jiecheng Chen, Dashan Fan, Jinyu Jiang, Ziyao Liu, Dang Zheng},
           pdftitle={Sharp pointwise convergence for the half-wave equation with critical potentials}}
\newcommand{\R}{\mathbb R}
\newcommand{\Q}{\mathbb Q}
\newcommand{\la}{\langle}
\newcommand{\ra}{\rangle}
\newcommand{\eps}{\varepsilon}
\newcommand{\loc}{\mathrm{loc}}
\newcommand{\supp}{\operatorname{supp}}
\newcommand{\ind}{\mathbf 1}
\newcommand{\F}{\mathcal F}

\newcommand{\cD}{\mathcal D}
\newcommand{\cS}{\mathcal S}

\newtheorem{theorem}{Theorem}[section]
\newtheorem{proposition}[theorem]{Proposition}
\newtheorem{lemma}[theorem]{Lemma}
\theoremstyle{remark}
\newtheorem*{remark}{Remark}
\numberwithin{equation}{section}
\allowdisplaybreaks[2]
\begin{document}
\begin{center}
{\LARGE\bfseries Sharp pointwise convergence for the half-wave equation\\
with critical potentials\par}
\vspace{10pt}
\begingroup
\newcommand{\affmark}[1]{\hyperlink{aff-#1}{#1}}
\newcommand{\addressline}[2]{%
  \par\noindent\hangindent=1.8em
  \makebox[1.8em][r]{\hypertarget{aff-#1}{\textsuperscript{#1}}}\,#2\par}
\centering\large
Jiecheng Chen\textsuperscript{\affmark{1}}\hspace{1.6em}%
Dashan Fan\textsuperscript{\affmark{1},\affmark{2}}\hspace{1.6em}%
Jinyu Jiang\textsuperscript{\affmark{1},\affmark{*}}\hspace{1.6em}%
Ziyao Liu\textsuperscript{\affmark{3}}\hspace{1.6em}%
Dang Zheng\footnote[1]{%
  \hypertarget{aff-1}{}\,School of Mathematical Sciences, Zhejiang Normal University, Jinhua 321004, China.
  \addressline{2}{Department of Mathematical Sciences, University of Wisconsin--Milwaukee, Milwaukee, WI 53211, USA.}
  \addressline{3}{General Education College (Department of Military and Physical Education), Jinhua University of Vocational Technology, Jinhua 321017, Zhejiang, China.}
  \addressline{*}{\textit{Corresponding author.} Jinyu Jiang, \href{mailto:jyjiang@zjnu.edu.cn}{\texttt{jyjiang@zjnu.edu.cn}}.}
  \noindent\hspace*{1.8em}\,\begin{tabular}{@{}l@{\enspace}l@{\qquad}l@{\enspace}l@{}}
    J.~Chen & \href{mailto:jcchen@zjnu.edu.cn}{\texttt{jcchen@zjnu.edu.cn}} &
    Z.~Liu & \href{mailto:zyliu0604@163.com}{\texttt{zyliu0604@163.com}}\\
    D.~Fan & \href{mailto:fan@uwm.edu}{\texttt{fan@uwm.edu}} &
    D.~Zheng & \href{mailto:202520500542@zjnu.edu.cn}{\texttt{202520500542@zjnu.edu.cn}}
  \end{tabular}}\par
\endgroup
\end{center}

\begin{abstract}
Let $n\ge2$, $1\le p\le\infty$ and $0\le V\in L_{\loc}^{n/2}(\R^n)$.
For both the Euclidean and the $(-\Delta+V)$-Sobolev spaces of order
$s\ge0$ we prove that $e^{it\sqrt{-\Delta+V}}f\to f$ almost everywhere
as $t\to0$ for every initial datum if and only if
\[
 s>\max\left\{\frac np-\frac{n-1}{2},\,\frac1p,\,\frac{n-1}{2n}\right\}.
\]
At equality each space contains a real $L^2$ datum with unbounded
evolution almost everywhere near zero. For sign-changing potentials
with $-\Delta+V\ge0$ we characterize existence and convergence by
heat semigroup estimates. For the corresponding Hardy spaces,
$0<p\le1$, the sharp range is $s\ge n/p-(n-1)/2$.
\end{abstract}


\section{Introduction}\label{intro}

Let $n\ge2$ and let $V$ be a real potential on $\R^n$. We write
\[
 H=-\Delta+V,\qquad U_t=e^{it\sqrt H}.
\]
Throughout we assume
\begin{equation}\label{base}
 V\in L_{\loc}^{n/2}(\R^n),\qquad
 h[u]=\int_{\R^n}(|\nabla u|^2+V|u|^2)\,dx\ge0\qquad (u\in C_c^\infty(\R^n)).
\end{equation}
The closure of $h$ defines the nonnegative operator $H$ (Lemma~\ref{formprop}).
The exponent $n/2$ is invariant under $V(x)\mapsto\lambda^2 V(\lambda x)$.
We impose no uniform bound on $\|V\|_{L^{n/2}(B(x,1))}$.
For $1\le p\le\infty$ and $s\ge0$ consider the Sobolev spaces
\begin{equation}\label{spaces}
 \begin{aligned}
 L_s^p(\R^n)&=(1-\Delta)^{-s/2}L^p(\R^n),\\
 L_{s,H}^p(\R^n)&=(1+H)^{-s/2}L^p(\R^n).
 \end{aligned}
\end{equation}
We determine the orders $s$ for which $U_tf\to f$ almost everywhere
as $t\to0$ for every $f$ in the given space.

For the free wave and $p=2$, time Sobolev embedding gives convergence
for $s>1/2$ (see \cite{Cow}). For the converse see M.~Wang and
S.~Zhao \cite[Theorem~1.6, $a=1$, $\delta=0$]{MWZ}. Ham, Ko and Lee \cite[Lemma A.2]{HKL}
disproved the weak maximal bound at equality. See \cite{HKL,DHL} for
divergence sets and \cite{RV,CLL} for bounds from $H^s$ to $L^r$.
At $r=2(n+1)/(n-1)$ the global bound from $\dot H^{n/(n+1)}$ was
proved in \cite[Theorem~1.1]{ALW} and \cite[Theorem~1.3]{LZ}.
For $1<p\le2$ the free sufficient condition $s>n/p-(n-1)/2$ follows
from \cite[Theorem~1.2 and (1.10)]{GLRS}. Related results on wave
equations and spherical maximal operators appear in \cite{Roncal,Rubin,Ruiz,SZ}.

For waves with potentials, C.~Wang and S.~Zhao \cite{WZ} studied sharp
Sobolev regularity for pointwise convergence. In three dimensions,
Beceanu and Goldberg \cite[Theorem~5]{BG} proved convergence for energy
data under global Kato and spectral assumptions. For $|V(x)|\lesssim
(1+|x|)^{-\delta}$ with $\delta>3$ and a resonance but no eigenvalue at
zero, An and Li \cite[Section~1.3, p.~9]{AL} transferred local maximal
estimates and almost everywhere convergence for the free half-wave
with $H^s$ data, $0\le s\le2$, to the absolutely continuous subspace.

For $p>2$ the sufficiency proofs in Theorems~\ref{maincrit} and~\ref{signed}
use critical local smoothing at exponent $2n/(n-1)$ with arbitrarily small
positive loss (Lemma~\ref{freebandlemma}). We use Guth, Wang and
Zhang~\cite[Theorem~1.2]{GWZ} for $n=2$ and OpenAI~\cite[Theorem~1.2]{OA} for $n\ge3$.

In either space in \eqref{spaces}, convergence for all data includes
the existence of the initial value $f\in L^2_{\loc}$ for every $g\in L^p$
and of the limit
\begin{equation}\label{truncate}
 U_tf=\lim_{R\to\infty}e^{it\sqrt H}(\ind_{B(0,R)}f)
 \quad\text{in }L^2_{\loc}\quad(t\in\R).
\end{equation}
For $f\in L^2$ this agrees with the spectral theorem.
For $g\ge0$ define $(1+H)^{-s/2}g$ by increasing limits from
$g_k=\ind_{B(0,k)}\min(g,k)$. For complex $g$ we require the images of
the four nonnegative parts to belong to $L^2_{\loc}$ separately.
In the next two theorems we require a representative agreeing
with \eqref{truncate} almost everywhere at each fixed time. Put $\mathcal M_V f=\sup_{t\in\Q,\ |t|\le1}|U_tf|$.

\pagebreak[3]
For nonnegative potentials, the two Sobolev scales have the same sharp regularity range.\par\nopagebreak
\begin{theorem}\label{maincrit}
Let $n\ge2$, $1\le p\le\infty$, $s\ge0$ and $0\le V\in L_{\loc}^{n/2}(\R^n)$.

\noindent\textup{(i)} The convergence
\begin{equation}\label{target}
 \lim_{t\to0}e^{it\sqrt{-\Delta+V}}f(x)=f(x)
 \qquad\text{for almost every }x\in\R^n
\end{equation}
holds for every $f=(1-\Delta)^{-s/2}g\in L_s^p(\R^n)$ if and only if
\[
 s>
 \begin{cases}
 \dfrac np-\dfrac{n-1}{2}, & 1\le p\le2,\\[5pt]
 \dfrac1p, & 2<p<\dfrac{2n}{n-1},\\[5pt]
 \dfrac{n-1}{2n}, & \dfrac{2n}{n-1}\le p\le\infty .
 \end{cases}
\]
The same equivalence holds for $f=(1+H)^{-s/2}g\in L_{s,H}^p(\R^n)$.

\noindent\textup{(ii)} In this range, for either class of data and every bounded ball $B$,
there are $0<\tau_B\le1$ and $C_B$, independent of $g$, such that
\[
 \Big\|\sup_{t\in\Q,\,|t|\le\tau_B}|U_tf|\Big\|_{L^2(B)}
 \le C_B\|g\|_p .
\]
For $1\le p\le2$ we may take $\tau_B=1$. In this same range, $f=(1+H)^{-s/2}g\in L_{s,H}^p(\R^n)$ also satisfies
\[
 \|\mathcal M_V f\|_2+\|\mathcal M_V f\|_p\le C\|g\|_p .
\]

\noindent\textup{(iii)} If
\[
 s\le\max\left\{\frac np-\frac{n-1}2,\,\frac1p,\,\frac{n-1}{2n}\right\},
\]
then each space contains a real-valued $f\in L^2(\R^n)$ such that
\begin{equation}\label{bad}
 \limsup_{\substack{t\downarrow0\\t\in\Q}}
 |e^{it\sqrt{-\Delta+V}}f(x)|=\infty\qquad\text{for almost every }x\in\R^n .
\end{equation}
In particular, equality is excluded in all three cases.
At $s=(n-1)/(2n)$ one datum in each class works for all $p\ge\frac{2n}{n-1}$.
\end{theorem}

\begin{remark}
Theorem~\ref{maincrit} extends to real $V\in L_{\loc}^{n/2}$ with
$H\ge0$ and a global Gaussian heat kernel bound
\begin{equation}\label{gauss}
 0\le p_u^H(x,y)\le C u^{-n/2}\exp(-c|x-y|^2/u),\qquad u>0 .
\end{equation}
In \eqref{bad} one decreasing sequence of positive rational times suffices
almost everywhere. The range is unchanged for $t\downarrow0$.
\end{remark}

For real potentials of either sign, convergence can also depend on the heat semigroup at large times.\par\nopagebreak
\begin{theorem}\label{signed}
Let $n\ge2$, $1\le p\le\infty$, $s\ge0$ and let $V\in L_{\loc}^{n/2}(\R^n)$
be real with $-\Delta+V\ge0$. For $n=2$ we interpret $\frac{2n}{n-2}$ as $\infty$. Put
\[
 T=\int_1^\infty e^{-uH}\,\frac{du}{u^{3/2}} .
\]
\begingroup\postdisplaypenalty=10000
\noindent\textup{(i)} For each class below, consider the following assertion.
For every $g\in L^p(\R^n)$ the corresponding $f$ is defined in $L^2_{\loc}$,
the limit in \eqref{truncate} exists in $L^2_{\loc}$ for every $t\in\R$, and
\[
 \lim_{t\to0}e^{it\sqrt{-\Delta+V}}f(x)=f(x)
 \qquad\text{for almost every }x\in\R^n .
\]
This assertion holds if and only if
\[
 s>
 \begin{cases}
 \dfrac np-\dfrac{n-1}{2}, & 1\le p\le2,\\[5pt]
 \dfrac1p, & 2<p<\dfrac{2n}{n-1},\\[5pt]
 \dfrac{n-1}{2n}, & \dfrac{2n}{n-1}\le p\le\infty
 \end{cases}
\]
\endgroup
and the corresponding heat semigroup estimate holds in the range specified below.

For $f=(1-\Delta)^{-s/2}g\in L_s^p(\R^n)$, no additional condition is needed
when $1\le p<\frac{2n}{n-2}$. For $\frac{2n}{n-2}\le p\le\infty$, we require
\begin{equation}\label{criterion}
 \|T(1-\Delta)^{-s/2}g\|_{L^2(B)}\le C_B\|g\|_{L^p(\R^n)} .
\end{equation}
For data in $L_s^p(\R^n)\cap L^2(\R^n)$, the regularity condition alone is necessary and sufficient for all $p$.

For $f=(1+H)^{-s/2}g\in L_{s,H}^p(\R^n)$, we require
\begin{equation}\label{smalltest}
 \|Tg\|_{L^2(B)}\le C_B\|g\|_{L^p(\R^n)} .
\end{equation}
This estimate is automatic for $2\le p<\frac{2n}{n-2}$.

In both estimates, $B$ is any bounded ball and $g$ ranges over the nonnegative bounded
functions of compact support, with $C_B$ independent of $g$.

\noindent\textup{(ii)} For either Sobolev space assume the regularity condition and, whenever required, the corresponding heat semigroup estimate.
For every bounded ball $B$ there are $0<\tau_B\le1$ and $C_B$, independent of $g$, such that
\[
 \Big\|\sup_{t\in\Q,\,|t|\le\tau_B}|U_tf|\Big\|_{L^2(B)}
 \le C_B\|g\|_p .
\]
For $1\le p\le2$ we may take $\tau_B=1$.

\noindent\textup{(iii)} If
\[
 s\le\max\left\{\frac np-\frac{n-1}2,\,\frac1p,\,\frac{n-1}{2n}\right\},
\]
then each space contains a real-valued $f\in L^2(\R^n)$ such that
\[
 \limsup_{\substack{t\downarrow0\\t\in\Q}}
 |e^{it\sqrt{-\Delta+V}}f(x)|=\infty\qquad\text{for almost every }x\in\R^n .
\]
\end{theorem}

\begin{remark}
(i) At $p=\infty$ both tests reduce to $T1\in L^2_{\loc}$ by positivity.
For $p\ge\frac{2n}{n-2}$, \eqref{truncate} can fail even for smooth bounded $V$.

(ii) For each $1\le p<2$ there are a smooth sign-changing $V$ and
$0\le g\in L^p$ such that $(1+H)^{-s/2}g\notin L^2_{\loc}$ for any $s>0$.
At $p=1$ both $V$ and $g$ can be taken compactly supported if $V$ is
allowed to be singular. The examples are given at the end of \hyperlink{signedexamples}{Section~\ref*{proofs}}.
\end{remark}

For $0<p\le1$ let $\mathcal H^p$ be the real Hardy space and
$\mathcal H_H^p$ the atomic Hardy space associated with $H$. Set
\begin{equation}\label{hpclasses}
 \begin{aligned}
 \mathcal H_s^p(\R^n)&=(1-\Delta)^{-s/2}\mathcal H^p(\R^n),\\
 \mathcal H_{s,H}^p(\R^n)&=(1+H)^{-s/2}\mathcal H_H^p(\R^n).
 \end{aligned}
\end{equation}
Section~\ref{hardysuff} gives the atomic definitions and the heat
regularization \eqref{hprealize} for the second space.
In each case convergence for all data includes the existence of an
$L^2$ initial value for every input $g$ in the corresponding Hardy space.
For the free maximal wave operator see Chen, Fan and Zhao \cite{CFZ}.

\pagebreak[3]
For both classes of Hardy space data, almost everywhere convergence holds at the endpoint.\par\nopagebreak
\begin{theorem}\label{hpthm}
Let $n\ge2$, $0<p\le1$, $s\ge0$ and let $V\in L_{\loc}^{n/2}(\R^n)$
be real with $-\Delta+V\ge0$.

\noindent\textup{(i)} The convergence
\[
 \lim_{t\to0}e^{it\sqrt{-\Delta+V}}f(x)=f(x)
 \qquad\text{for almost every }x\in\R^n
\]
holds for every $f=(1-\Delta)^{-s/2}g\in\mathcal H_s^p(\R^n)$ if and only if
\begin{equation}\label{hprange}
 s\ge\frac np-\frac{n-1}2 .
\end{equation}
The same equivalence holds for $f=(1+H)^{-s/2}g\in\mathcal H_{s,H}^p(\R^n)$.
In this range $U_tf$ has a representative continuous in $t$ on $[-1,1]$ for almost every $x$.

\noindent\textup{(ii)} In the convergence range, if $f=(1-\Delta)^{-s/2}g\in\mathcal H_s^p(\R^n)$,
then for every bounded ball $B$,
\begin{equation}\label{hpeuc}
 \|\mathcal M_V f\|_{L^2(B)}\le C_B\|g\|_{\mathcal H^p}.
\end{equation}
If $f=(1+H)^{-s/2}g\in\mathcal H_{s,H}^p(\R^n)$, then we have the global estimate
\begin{equation}\label{hpoper}
 \|\mathcal M_V f\|_2+\|\mathcal M_V f\|_p\le C\|g\|_{\mathcal H_H^p}.
\end{equation}

\noindent\textup{(iii)} There exist real-valued $f_0,f_H\in L^2(\R^n)$ such that for all
\[
 0<p\le1,\qquad 0\le s<\frac np-\frac{n-1}2,
\]
we have $f_0\in\mathcal H_s^p(\R^n)$ and $f_H\in\mathcal H_{s,H}^p(\R^n)$. For both $f=f_0$ and $f=f_H$,
\[
 \limsup_{\substack{t\downarrow0\\t\in\Q}}
 |e^{it\sqrt{-\Delta+V}}f(x)|=\infty\qquad\text{for almost every }x\in\R^n .
\]
Thus in this range the weak $L^p$ maximal estimate fails on every ball of positive radius
for both classes, even for $L^2$ data.
\end{theorem}

\begin{remark}
At $p=1$ the Hardy spaces admit the excluded $L^1$ endpoint $(n+1)/2$.
For $p<1$ replacing $\mathcal H_H^p$ by $\mathcal H^p$ in \eqref{hpoper}
can destroy even local weak type.
Under \eqref{hprange}, \eqref{gauss} and $\sup_z\|V\|_{L^{n/2}(B(z,1))}<\infty$,
the Euclidean bound is global into $L^p$ for $n/(n+1)<p\le1$
and into weak $L^p$ at equality. This is sharp even for smooth compactly
supported $V\ge0$. For $V=0$ strong type holds throughout $0<p\le1$,
while for general smooth $V\ge0$ weak type can fail throughout. See the end of \hyperlink{hardyexamples}{Section~\ref*{hardy}} for the proofs.
\end{remark}

Section~\ref{local} collects the lemmas used in the proofs of the three theorems. Section~\ref{sufficiency} proves the sufficiency part of Theorem~\ref{maincrit}.
For necessity, Section~\ref{necessity} constructs the free counterexamples and transfers them to all potentials satisfying \eqref{base}.
Sections~\ref{proofs} and~\ref{hardy} prove Theorems~\ref{signed} and~\ref{hpthm}, respectively.

We use the spatial Fourier transform $\widehat f(\xi)=\int_{\R^n}e^{-ix\cdot\xi}f(x)\,dx$.
In the proofs put $D=\sqrt{-\Delta}$, $J=(1-\Delta)^{1/2}$,
$M_s=(1+H)^{-s/2}$, $H^s=L_s^2$, $\la\xi\ra=(1+|\xi|^2)^{1/2}$ and
\[
 q=\frac{2n}{n-1},\qquad a(p)=\max\left\{\frac np-\frac{n-1}2,
 \frac1p,\frac1q\right\},\qquad 1/\infty=0.
\]
Constants in $\lesssim$ and $\asymp$ may depend on dimension,
fixed exponents and cutoffs, and locally on $V$ and the observation ball.
Where both versions are listed, theorem numbers refer to the cited arXiv version.

\section{Some lemmas}\label{local}

\subsection{Lemmas for Theorems~\ref{maincrit}--\ref{hpthm}}\label{commonlemmas}

\begin{lemma}\label{formprop}
Assume \eqref{base}. The form $h$ is closable in $L^2$ and its closure defines a nonnegative self-adjoint operator $H$.
The semigroup $e^{-aH}$ preserves positivity and, if $V\ge0$,
\[
 0\le e^{-aH}g\le e^{a\Delta}g,\qquad a>0,\quad 0\le g\in L^2 .
\]
Let $\rho_j\ge0$ be even mollifiers of mass one supported in $B(0,1/j)$.
Set $V_j=\rho_j*V$ and $H_j=-\Delta+V_j$. For each $t\in\R$ we have strong convergence on $L^2$,
\[
 (1+H_j)^{-1}\to(1+H)^{-1},\qquad
 \cos(t\sqrt{H_j})\to\cos(t\sqrt H).
\]
Suppose $\widetilde V$ also satisfies \eqref{base}, $\widetilde H=-\Delta+\widetilde V$ and $g,\widetilde g\in L^2$.
If $V=\widetilde V$ and $g=\widetilde g$ a.e.\ on $B(x,R)$, then
\[
 \cos(t\sqrt H)g=\cos(t\sqrt{\widetilde H})\widetilde g
 \quad\text{in }L^2(B(x,R-|t|)),\qquad |t|<R.
\]
\end{lemma}

\begin{proof}
By \eqref{base}, $h_j[u]=\int\rho_j(y)h[u(\cdot-y)]\,dy\ge0$ on $C_c^\infty$.
The first Dirichlet eigenvalue on $B(0,j)$ is positive. Otherwise a nonnegative first eigenfunction extended by zero minimizes the form on a larger ball, contradicting interior positivity.
The maximum principle gives a unique $b_j>0$ with $H_jb_j=0$ and boundary value one. Set $F_j=\nabla\log b_j$. Testing with $\phi^2/b_j$ for real $\phi\in C_c^\infty(B(0,j))$ gives
\begin{equation}\label{log}
 V_j=\operatorname{div}F_j+|F_j|^2,\qquad
 \int\phi^2|F_j|^2\le2\int\phi^2|V_j|+4\int|\nabla\phi|^2 .
\end{equation}
Since $V_j\to V$ in $L^1_{\loc}$, pass diagonally to $F_j\rightharpoonup F$ in $L^2_{\loc}$ and $|F_j|^2dx\to\mu$ against $C_c$.
Lower semicontinuity and integration by parts give
\[
 \nu=\mu-|F|^2dx=(V-|F|^2)dx-\operatorname{div}F\ge0,\qquad
 h[u]=\|(\nabla-F)u\|_2^2+\|u\|_{L^2(\nu)}^2 .
\]
Let real $u_k\in C_c^\infty$ be form Cauchy with $u_k\to0$ in $L^2$. Since $Fu_k\to0$ in $L^1_{\loc}$, $(\nabla-F)u_k\to0$ distributionally. Thus along a subsequence,
\[
 (\nabla-F)u_k\to0\quad (L^2),\qquad
 u_k\to0\quad (dx\text{-a.e.}),\qquad
 u_k\to v\quad (L^2(\nu),\ \nu\text{-a.e.}).
\]
For $A=\arctan$, $|rA'(r)|\le1$. Dominated convergence gives
\[
 \nabla A(u_k)=A'(u_k)(\nabla-F)u_k+Fu_kA'(u_k)\to0\quad(L^2_{\loc}).
\]
Thus for $\phi\in C_c^\infty$,
\[
 \int|\phi A(u_k)|^2\,d\nu
 =\int |\phi A(u_k)|^2(V-|F|^2)\,dx
 +\int F\cdot\nabla|\phi A(u_k)|^2\,dx\longrightarrow0.
\]
Fatou gives $v=0$, proving closability by separation of real and imaginary parts.

By Jensen's inequality and core approximation, $h[\rho_j*u]\le h_j[u]$.
If $u_j=(I+H_j)^{-1}g\rightharpoonup u$ along a subsequence, then $\rho_j*u_j\rightharpoonup u$.
Lower semicontinuity, minimality and $h_j[v]\to h[v]$ for $v\in C_c^\infty$ yield
\[
 h[u]+\|u-g\|_2^2\le\liminf_j(h_j[u_j]+\|u_j-g\|_2^2)
 \le\limsup_j(h_j[u_j]+\|u_j-g\|_2^2)\le h[v]+\|v-g\|_2^2 .
\]
Taking the infimum over $v$ yields $u=(I+H)^{-1}g$ and convergence of both terms, hence $u_j\to u$ strongly. Spectral cutoff gives convergence of cosines since the spectral measures converge on $C_c$ with fixed mass.

Likewise we obtain Dirichlet exhaustion on balls $\Omega\supset\overline{B(x,R)}$.
For smooth $W$ put $D_\Omega=\sqrt{-\Delta_\Omega}$. With zero initial velocity,
\[
 u(t)=\cos(tD_\Omega)g-\int_0^t
 \frac{\sin((t-v)D_\Omega)}{D_\Omega}\,W u(v)\,dv .
\]
Both free propagators have speed one by shrinking-ball energy and density.
For matching potentials and data on $B(x,R)$ the Picard series terms satisfy
\[
 \|u_k(t)\|_2\le \frac{\|W\|_\infty^k|t|^{2k}}{(2k)!}\|g\|_2,
 \qquad u_k(t)=\widetilde u_k(t)\ \text{on } B(x,R-|t|).
\]
For $V_j,\widetilde V_j$ replace $R$ by $R-1/j$. Let $\Omega\uparrow\R^n$, then $j\to\infty$ on $B(x,r)$ and $r\uparrow R-|t|$.
Since $V_j$ is bounded on each ball, the heat product formula gives positivity and, if $V_j\ge0$, free heat domination. The same limits give positivity and, for $V\ge0$, \eqref{gauss}.
\end{proof}

Use smooth dyadic partitions $P_M,P_N^t$ by fixed dilates on $|\xi|\in[M/2,2M]$, $|\lambda|\in[N/2,2N]$, starting with balls of radius two at $M,N=1$. Put $g_M=P_Mg$, $a_+(t)=\ind_{t>0}e^{-t}$, $H_W=-\Delta+W$ and $R_\lambda=(-\Delta+(1-i\lambda)^2)^{-1}$. For $\eps>0$, $r\in\{2,q\}$ set
\[
 B_r(N,M)=
 \begin{cases}
 1,&M/16<N<16M,\quad r=2,\\
 M^\eps,&M/16<N<16M,\quad r=q,\\
 N^{-1/r}\min(1,(N/M)^2),&N\le M/16\ \text{or}\ N\ge16M .
 \end{cases}
\]

\begin{lemma}\label{freebandlemma}
Let $\eps>0$, $r\in\{2,q\}$ and $g_M\in L^r$. Then
\begin{equation}\label{freebands}
 \|P_N^t(a_+ \cos(tD)g_M)\|_{L^r_{x,t}}\lesssim_\eps B_r(N,M)\|g_M\|_r .
\end{equation}
\end{lemma}

\begin{proof}
For comparable bands use unitarity at $r=2$ and local smoothing at $r=q$ (cf.\ \cite{Sogge,SSS,MSS,Wolff}),
\[
 \|e^{\pm itD}g_M\|_{L^q(\R^n\times[1,2])}\lesssim_\eps M^\eps\|g_M\|_q,
 \qquad M\ge2 .
\]
For $n=2$ apply \cite[Theorem~1.2]{GWZ} to $(g_M,\pm iDg_M)$ with $\|J^\eps g_M\|_4+\|J^{\eps-1}Dg_M\|_4\lesssim M^\eps\|g_M\|_4$.
For $n\ge3$ use \cite[Theorem~1.2, (1.2), p.~4]{OA} with a real even annular cutoff equal to one on the band, conjugation and $[\log(2+M)]^{2/q}\lesssim_\eps M^\eps$.
Only sufficiency for $p>2$ needs this input.
Dilate to $[l,2l]$ (uniform kernel $L^1$ bounds for $lM<2$). For $g_M,Dg_M$ sum using
\[
 \sum_{l\in 2^{\mathbb Z}}e^{-l}l^{1/q}(1+lM)^\eps\lesssim_\eps M^\eps
\]
to obtain
\begin{equation}\label{freeglobal}
 \|a_+ \cos(tD)g_M\|_{L^q_{x,t}}+
 M^{-1}\|a_+(\partial_t \cos(tD))g_M\|_{L^q_{x,t}}
 \lesssim_\eps M^\eps\|g_M\|_q .
\end{equation}
For $M=1$ the localized symbol derivatives grow polynomially in $t$. The time projections are uniformly $L^1$ bounded.

With time transform phase $+it\lambda$, the spectral theorem gives
\[
 \F_t\big(a_+\cos(t\sqrt{H_W})\big)
 =(1-i\lambda)\big(H_W+(1-i\lambda)^2\big)^{-1},\qquad H_W\ge0 .
\]
For $W=0$ and separated bands, derivatives in $\lambda/N,\xi/M$ are $O(N/\max(M,N)^2)$.
Inversion with slightly enlarged spatial cutoff bounds the kernel by
\[
 C_k N^2\max(M,N)^{-2}\la Nt\ra^{-k}M^n\la Mx\ra^{-k} .
\]
Its $L_t^rL_x^1$ norm is $O(B_r)$, so Young's inequality gives the claim.
\end{proof}

Let $\mathcal R_N$ have time multiplier $\chi_N(\lambda)R_\lambda$ with a smooth enlarged cutoff equal to one on the band, of the same dilation type.
For $\tau=\lambda/N$, $z=N^{-1}-i\tau$, $r=|X|$, the kernel of $R_\lambda$ is
\[
 N^{n-2}\mathcal K_z(Nx),\qquad
 \mathcal K_z(X)=(2\pi)^{-n/2}(z/r)^{n/2-1}K_{n/2-1}(zr).
\]
Use Gaussian integration for $z>0$ and continue to $\Re z>0$.
For $|z|\asymp1$, the Bessel expansions \cite[\S\S 10.27, 10.31, 10.40]{NIST} give uniformly
\begin{equation}\label{bess}
\begin{aligned}
 r\le1:\quad &|\partial_\tau^j \mathcal K_z|\lesssim_j r^{2-n}\quad(n\ge3),\qquad
 \mathcal K_z=-(2\pi)^{-1}\log r+c(z)+A_z\quad(n=2),\\
 r\ge1:\quad &\mathcal K_z=e^{-zr}r^{-(n-1)/2}b(r,\tau),\qquad
 |\partial_\tau^j\partial_r^k b|\lesssim_{j,k}r^{-k}.
\end{aligned}
\end{equation}
Here $|\partial_\tau^j\nabla_X^k A_z|\lesssim_j r^{2-k}(1+|\log r|)$
for $k\le2$. For large arguments apply Cauchy's formula after removing
the exponential in a sector slightly larger than $|\arg z|\le\pi/2$.

We need a mixed norm version of free resolvent bounds (cf.\ \cite{KRS,KL}).
Write $X_r^v=L_x^v L_t^r$.

\begin{lemma}\label{highres}
Let $n\ge3$, $1/P=1/Q+2/n$ and
$(1/Q,d)=(1/2-1/n,1/2)$ for $r=2$, $(1/q-1/n^2,1/n)$ for $r=q$. Then
\begin{equation}\label{rbound}
 \|\mathcal R_N h\|_{X_r^Q}+N^d\|\mathcal R_N h\|_{X_r^2}
 \lesssim\|h\|_{X_r^P}.
\end{equation}
\end{lemma}

\begin{proof}
Spatial and temporal dilation gives the factor $N^{-2+n/P-n/v}$ for $X_r^v$, equal to $1$ at $Q$ and $N^{-d-1/2}$ at $2$.
On $|X|\le2$, \eqref{bess} and two integrations by parts in $\tau$ bound the time kernel in $L^1$ by $C|X|^{2-n}$.
Use fractional integration at $Q$ and Young at $2$, since $(3/2-1/P)^{-1}<n/(n-2)$.

For a smooth radial piece $\mathcal R_L^{\rm ann}$ on $|X|\sim L$,
$L\ge1$ dyadic, put $E=e^{-cL/N}$, $u=2n/(n+2)$. We show
\begin{align}
 \|\mathcal R_L^{\rm ann}\|_{X_2^u\to X_2^2}&\lesssim L^{1/2}E,\label{st1}\\
 \|\mathcal R_L^{\rm ann}\|_{X_2^u\to X_2^{u'}}&\lesssim L^{-1/n}E.\label{st2}
\end{align}
Its multiplier at spatial radius $\rho=|\xi|$ satisfies
\[
 |m_L(\rho,\tau)|\lesssim_k LE\big(1+L\big|\rho-|\tau|\big|\big)^{-k}.
\]
For $\rho\asymp|\tau|\asymp1$ spherical stationary phase gives $L^{-(n-1)/2}$ with phases $(\tau\pm\rho)r$.
Integrate radially by parts, gaining $L^{-1}$ per amplitude derivative by \eqref{bess} after decreasing $c$.
Elsewhere for $N>1$, $|\nabla_X(\tau|X|-X\cdot\xi)|\gtrsim1+\rho$.
For $N=1$ use this at large $\rho$ and exponential decay otherwise.

Let $K_A$ denote the piece of $\widehat{dS}$ for the unit sphere on $|X|\sim A\ge1$.
By stationary phase and the cap measure bound,
\[
 \|K_A\|_\infty\lesssim A^{-(n-1)/2},\qquad
 |\widehat K_A(\xi)|\lesssim\int A^n\la A(\xi-\omega)\ra^{-n-1}dS(\omega)\lesssim A .
\]
Interpolate, sum dyadically (Young near zero), pair with $f$ and dilate,
\[
 \|K_A*\|_{u\to u'}\lesssim A^{-(n-1)/2+(n+1)/u'}=A^{-1/n},\qquad
 \|\widehat f(\rho\,\cdot)\|_{L^2(dS)}\lesssim\rho^{-n/u'}\|f\|_u .
\]
As $n-1-2n/u'=1$, Plancherel gives
\[
 \|m_L(|D|,\tau)f\|_2^2\lesssim
 \|f\|_u^2\int_0^\infty |m_L(\rho,\tau)|^2\rho\,d\rho
 \lesssim LE^2\|f\|_u^2 .
\]
Time Plancherel and Minkowski give \eqref{st1}.

Removing $e^{i\tau|X|}$ by time translation and integrating twice by parts bounds the time kernel in $L^1$ by $CL^{-(n-1)/2}E$. Hence for $1\le s\le\infty$,
\[
 \|\mathcal R_L^{\rm ann}\|_{X_s^1\to X_s^\infty}\lesssim L^{-(n-1)/2}E,\qquad
 \|\mathcal R_L^{\rm ann}\|_{X_s^1\to X_s^2}\lesssim L^{1/2}E .
\]
The first bound at $s=2$ with weight $2/n$ and $\|m_L\|_\infty\lesssim LE$ give \eqref{st2}.
For $r=q$ interpolate \eqref{st1}, \eqref{st2} and the first bound at $s=\infty$ with weights $(n-2,1,1)/n$,
\[
 \frac1P=\frac{n-1}{nu}+\frac1n,\qquad
 \frac1Q=\frac{n-2}{2n}+\frac1{nu'},\qquad
 L^{(n-2)/(2n)}L^{-1/n^2}L^{-(n-1)/(2n)}\le L^{-1/(2n)} .
\]
For output $X_q^2$ use \eqref{st1} and the second bound at $s=\infty$ with weights $(n-1,1)/n$. Thus
\[
 \|\mathcal R_L^{\rm ann}\|_{X_q^P\to X_q^Q}\lesssim L^{-1/(2n)}E,\qquad
 \|\mathcal R_L^{\rm ann}\|_{X_q^P\to X_q^2}\lesssim L^{1/2}E .
\]
Sum using $\sum L^{1/2}E\lesssim N^{1/2}$ and restore the scale.
\end{proof}

For $g_M\in L^2\cap L^q$ set $u=P_N^t(a_+\cos(tD)g_M)$, $w=a_+(\cos(t\sqrt{H_W})-\cos(tD))g_M$.
Subscript $y$ denotes data $g_M(\cdot-y)$. For $W\in C_c^\infty$, $H_W\ge0$, the resolvent identity gives $v=P_N^t w=-\mathcal R_N h$ with $h=W(u+v)$.

\begin{proposition}\label{nd}
Let $n\ge3$, $W\in C_c^\infty(\R^n;\R)$ with $\|W\|_{n/2}$ small.
For all bands and $\eps>0$,
\[
 \|v\|_{X_q^2}\lesssim_\eps(M/N)^{1/n}B_q\|g_M\|_q,\qquad
 \|v_y\|_{L^2_{y,x,t}}\lesssim_C N^{-1/2}B_2\|g_M\|_2
 \quad (|\supp W|\le C).
\]
\end{proposition}

\begin{proof}
Sobolev gives $H_W\ge0$. By time Bernstein and compact support of $W$, $u,v\in L^2_{x,t}$ imply $h\in X_r^P$ for both pairs in Lemma~\ref{highres}. Thus \eqref{rbound} gives
\[
 \|v\|_{X_r^Q}+N^d\|v\|_{X_r^2}\lesssim\|Wu\|_{X_r^P}
 +\|W\|_{n/2}\|v\|_{X_r^Q}.
\]
The left side is finite. Absorb the last term and use Minkowski and Bernstein,
\[
 \|Wu\|_{X_q^P}\lesssim\|u\|_{X_q^Q}\lesssim M^{1/n}\|u\|_{L^q_{x,t}},\qquad
 \|Wu_y\|_{L_y^2 X_2^P}\le\|W\|_P\|u\|_{L^2_{x,t}}.
\]
Here $Q\ge q$ in the first bound and $P\le\min(2,n/2)$ in the second. Apply the support bound and Lemma~\ref{freebandlemma}.
\end{proof}

\begin{proposition}\label{plane}
Let $n=2$, $F\in C_c^\infty(\R^2;\R^2)$ and
$W=\operatorname{div}F+|F|^2$ with $\|F\|_2+\|W\|_1\le c_0$
for $c_0>0$ small and absolute. Uniformly in $\supp F$, $\|F\|_\infty$
and derivatives of $F$, for all bands and $\eps>0$,
\[
 \|v\|_{X_4^2}\lesssim_\eps (M/N)^{1/2}(1+M/N)B_4\|g_M\|_4,\qquad
 \|v_y\|_{L^2_{y,x,t}}\lesssim N^{-1/2}(1+M/N)^{3/2}B_2\|g_M\|_2 .
\]
\end{proposition}

\begin{proof}
We have $H_W=(\nabla-F)^*(\nabla-F)\ge0$. Put $G_N=(-\Delta+N^2)^{-1}$ and $E_\lambda=R_\lambda-G_N$.
In $\widehat h=W(\widehat u-R_\lambda\widehat h)$ use $(I+WG_N)^{-1}=I-W(H_W+N^2)^{-1}$ on $L^2$ to obtain
\begin{equation}\label{pl-tr}
 \widehat h=T_N(\widehat u-E_\lambda\widehat h),\qquad
 T_N=(I+WG_N)^{-1}W=W-W(H_W+N^2)^{-1}W .
\end{equation}
Take a scaled smooth partition $\psi_j$ of unity on $Q_j=N^{-1}(j+(-2,2)^2)$, $j\in\mathbb Z^2$. Set $b_j=\|F\|_{L^2(Q_j)}$, $B_j=W^{1,4}(Q_j)$ with dual $B_j'$,
\[
 \|f\|_{B_j}=N^{1/2}(\|f\|_{L^4(Q_j)}+N^{-1}\|\nabla f\|_{L^4(Q_j)}),
 \qquad
 \mathcal E_j(\phi)^2=\int_{Q_j}(|(\nabla-F)\phi|^2+N^2|\phi|^2).
\]
On $Q_j$, Sobolev embedding and $\nabla\phi=(\nabla-F)\phi+F\phi$ give
\[
 \|f\|_\infty\lesssim\|f\|_{B_j},\qquad
 N^{1/2}\|\phi\|_4\lesssim N^{1/2}\|\nabla\phi\|_{4/3}+N\|\phi\|_2
 \lesssim\mathcal E_j(\phi)+b_jN^{1/2}\|\phi\|_4.
\]
Absorb the last term and integrate by parts,
\[
 |\la W\psi_j f,\phi\ra|=
 \left|\int F\cdot(\psi_j f\,\overline{(\nabla-F)\phi}
             +\bar\phi\nabla(\psi_j f))\right|
 \lesssim b_j\|f\|_{B_j}\mathcal E_j(\phi).
\]
For $z=(H_W+N^2)^{-1}W\psi_j f$ take $d=\min(N\operatorname{dist}(\cdot,Q_j)/2,L)$.
Testing against $e^{2d}z$ gives
\[
 \|(\nabla-F)(e^dz)\|_2^2+\int (N^2-|\nabla d|^2)|e^dz|^2
 =\Re\la W\psi_j f,z\ra\lesssim b_j\|f\|_{B_j}\mathcal E_j(z).
\]
By $|\nabla d|\le N/2$ and the product rule the left side controls
\[
 \int e^{2d}(|(\nabla-F)z|^2+N^2|z|^2)
 \gtrsim e^{2\inf_{Q_i}d}\mathcal E_i(z)^2 .
\]
Hence $\mathcal E_i(z)\lesssim e^{-c|i-j|}b_j\|f\|_{B_j}$ as $L\to\infty$.
Pair again and use $B_i\hookrightarrow L^\infty$ for the multiplication term,
\begin{equation}\label{pl-ti}
 \|\psi_i T_N\psi_j\|_{B_j\to B_i'}
 \lesssim \ind_{\{|i-j|\le6\}}\int_{Q_i}|W|+e^{-c|i-j|}b_i b_j .
\end{equation}
Bounded overlap and $2b_i b_j\le b_i^2+b_j^2$ bound the sum of \eqref{pl-ti} by $C(\|W\|_1+\|F\|_2^2)$.

For kernels restricted to $Q_i\times Q_j$, put
$D_{ij}=(1+|i-j|)^{-1/2}e^{-c|i-j|/N}$. For $r=2,4$,
\begin{align}
 \int\|\F^{-1}_\lambda(\chi_N E_\lambda)_{ij}(t)\|_{B_j'\to B_i}\,dt
 &\lesssim1,\label{pl-e}\\
 \int\|\F^{-1}_\lambda(\chi_N R_\lambda)_{ij}(t)\|_{B_j'\to L^r(Q_i)}\,dt
 &\lesssim N^{-2/r}D_{ij}.\label{pl-r}
\end{align}
Set $Nx=i+X$, $Ny=j+Y$, $Z=i-j+X-Y$. The spaces $B_i,B_j$ become $W^{1,4}$ on fixed squares and the kernels become $\mathcal K_z(Z),\mathcal K_1(Z)$.
Two $\tau$ derivatives control the scale invariant $L^1_t$ norm.
For $l=|i-j|\ge10$, $||Z|-l|\lesssim1$. By \eqref{bess}, after a time translation,
\[
 |\partial_\tau^a\nabla_Z^k(e^{-i\tau l}\mathcal K_z(Z))|
 +|\nabla_Z^k\mathcal K_1(Z)|\lesssim D_{ij},\qquad 0\le a,k\le2 .
\]
Pair in $Y$ and rescale, gaining $N^{-2/r}$ in $L^r$.

For $l<10$ only $|Z|\le1$ matters. Cancellation of the logarithms gives
\[
 \mathcal K_z-\mathcal K_1=c(z)-c(1)+A_z-A_1,\qquad
 |\partial_\tau^a\nabla_Z^k(A_z-A_1)|\lesssim |Z|^{2-k}(1+|\log|Z||),
 \quad 0\le a,k\le2 .
\]
Boundary terms from the remainders on $|Z|=\sigma$ are $O(\sigma^2(1+|\log\sigma|))$, so the mixed derivatives carry no diagonal mass. Thus \eqref{pl-e} follows from
\[
 \|\partial_\tau^a(\mathcal K_z-\mathcal K_1)\|_{W_X^{1,4}(W_Y^{1,4})}^4
 \lesssim\int_0^1 r(1+|\log r|)^4\,dr<\infty .
\]
For \eqref{pl-r}, Hahn--Banach gives for $h\in B_j'$ in scaled coordinates
\[
 h(f)=\int (h_0 f+h'\cdot\nabla f)\,dY,\qquad
 \|h_0\|_{4/3}+\|h'\|_{4/3}\lesssim\|h\|_{B_j'} .
\]
Testing against $C_c^\infty$ in $X$ ensures independence of representation.
Since $|\partial_\tau^a\mathcal K_z|+|\partial_\tau^a\nabla_Y\mathcal K_z|\lesssim 1+|Z|^{-1}$ for $a\le2$, apply fractional integration $L^{4/3}\to L^4$ and local H\"older for $L^2$.

Take $\mathcal Z=L_t^4,L_{y,t}^2$ for $r=4,2$ respectively, initially restricting $y$ to bounded balls and omitting subscripts. Set $A=\sup_j\|u\|_{\mathcal Z(B_j)}$, $D_*=\sum_j\|\psi_j h\|_{\mathcal Z(B_j')}$.
Compact support of $W$, $L^2(Q_j)\subset B_j'$, time Bernstein and $\sup_y\|h_y\|_{L^2_{x,t}}\lesssim_W\|g_M\|_2$ give $D_*<\infty$.
By \eqref{pl-tr}, \eqref{pl-ti}, \eqref{pl-e} and Young in time ($\chi_N=1$ on $\supp\widehat h$),
\[
 D_*\lesssim(\|W\|_1+\|F\|_2^2)(A+D_*)\quad\Longrightarrow\quad D_*\lesssim A .
\]
Exhaust translations by monotone convergence. By \eqref{pl-r}, Fubini and H\"older,
\[
 \|v\|_{L^2(Q_i;\mathcal Z)}\lesssim N^{-1}\sum_jD_{ij}\|\psi_j h\|_{\mathcal Z(B_j')},
 \qquad
 \|v\|_{L_x^2\mathcal Z}\lesssim N^{-1/2} A
\]
since $\sum_iD_{ij}^2\lesssim\sum_{k\ge0}e^{-2ck/N}\lesssim N$.

For $r=4$, Bernstein gives $A\lesssim M^{1/2}(1+M/N)\|u\|_{L^4_{x,t}}$.
For $r=2$ use the scaled Gagliardo--Nirenberg inequality on $Q_j$,
\[
 \|f\|_4^2\lesssim\|f\|_2(N\|f\|_2+\|\nabla f\|_2).
\]
Apply this to $f(\cdot-y)$ and integrate in $y$. By Fubini and Cauchy--Schwarz, for $M$-band $f$,
\[
 \|f(\cdot-y)\|_{L_y^2L^4(Q_j)}^2
 \lesssim |Q_j|\|f\|_2(N\|f\|_2+\|\nabla f\|_2)
 \lesssim N^{-1}(1+M/N)\|f\|_2^2 .
\]
Applying this to the untranslated $u_0,\nabla u_0$ yields $A\lesssim(1+M/N)^{3/2}\|u_0\|_{L^2_{x,t}}$. Now use \eqref{freebands}.
\end{proof}

Write $B_r=B(x_0,r)$. Take $\eta\in C_c^\infty(B_r)$, $0\le\eta\le1$, $\eta=1$ on $B_{r/2}$. For $n\ge3$, $L^{n/2}_{\loc}$ convergence permits $W_j=\eta V_j$ in Proposition~\ref{nd} for small $r$ and large $j$.
For $n=2$ take $0<r<R$, $1/j<R$, $\overline B_R\subset B(0,j)$.
Test \eqref{log} by approximation with $\log(R/|x-x_0|)/\log(R/r)$ clipped to $[0,1]$. Its Dirichlet energy $2\pi/\log(R/r)$ gives
\[
 \int_{B_r}|F_j|^2\le2\int_{B_{2R}}|V|+\frac{8\pi}{\log(R/r)} .
\]
For a smooth cutoff $\eta$ as above with $\|\nabla\eta\|_2\lesssim1$,
\begin{align*}
 W_j&=\operatorname{div}(\eta F_j)+|\eta F_j|^2
 =\eta V_j+\nabla\eta\cdot F_j+(\eta^2-\eta)|F_j|^2,\\
 \|\eta F_j\|_2+\|W_j\|_1&\le\int_{B_{2R}}|V|+C\|F_j\|_{L^2(B_r)}
 +\|F_j\|_{L^2(B_r)}^2 .
\end{align*}
Choose $R$ then $r/R$ small for Proposition~\ref{plane}.
In both cases take a countable cover by $B=B(x_0,\ell)$ with $\ell<1/8$, $W_j=V_j$ on $8B$ for large $j$.

\begin{lemma}\label{transferbands}
Let $\zeta$ be smooth and even, supported in $(-3\ell,3\ell)$ and one
on $[-2\ell,2\ell]$. Set
\[
 Lg=\zeta\ind_B\cos(t\sqrt H)g,\qquad
 L'g=\zeta\ind_B\big(\cos(t\sqrt H)-\cos(tD)\big)g .
\]
For $2\le r\le q$, $\eps>0$ and
$0<\delta<\min(1/8,1/(2n))$,
\begin{align}
 \|Lg_M\|_{L_x^2 C_t^\delta}
 &\lesssim_\eps M^{1/r+\delta+\eps}\|g_M\|_r,\label{dy1}\\
 \|P_N^t Lg\|_{L_x^2 L_t^r}
 &\lesssim_\eps N^\eps\|g\|_r,\label{dy2}\\
 \|P_N^t L'[g(\cdot-y)]\|_{L^2_{y,x,t}}
 &\lesssim_\eps N^{-1/2+\eps}\|g\|_2,\label{dy3}\\
 \|L'[g_M(\cdot-y)]\|_{L^2_{y,x}C_t^\delta}
 &\lesssim_\eps M^{\delta+\eps}\|g_M\|_2 .\label{dy4}
\end{align}
In \eqref{dy1}--\eqref{dy2} take data initially in $L^2\cap L^r$.
We take scalar H\"older norms before the $L^2$ norm.
Constants may depend on $B,\zeta,\delta$.
\end{lemma}

\begin{proof}
Take $V=W_j$, $0<\eps\le1/8$ and $d=1/n$.
Propositions~\ref{nd} and~\ref{plane} give the following bounds up to constants
\[
 \begin{array}{c|ccc}
 &M/16<N<16M&N\ge16M&M\ge16N\\ \hline
 \|P_N^t w\|_{X_q^2}/\|g_M\|_q&M^\eps&N^{-1/q}(M/N)^d&N^{-1/q}(N/M)^{1-d}\\
 \|P_N^t w_y\|_{L^2_{y,x,t}}/\|g_M\|_2&N^{-1/2}&N^{-1}&N^{-1}(N/M)^{1/2}
 \end{array}
\]
For $C_t^\delta$, Bernstein multiplies the rows by $N^{1/q+\delta},N^{1/2+\delta}$. Since $0<\delta<\min(d,1/2)$,
\begin{align*}
 \sum_{N\le M/16}N^\delta(N/M)^{1-d}
 +\sum_{N\ge16M}N^\delta(M/N)^d&\lesssim M^\delta,\\
 M^{-1/2}\sum_{N\le M/16}N^\delta
 +\sum_{N\ge16M}N^{-1/2+\delta}&\lesssim M^{-1/2+\delta}.
\end{align*}
Comparable bands give the powers in \eqref{dy1} at $q$ and \eqref{dy4}.
Add the time reflection and multiply by the Lipschitz function $m(t)=\zeta(t)e^{|t|}$. At zero use $L^2$ continuity.

For the remaining terms use
\[
 \|f(x,\cdot)\|_{C^\delta}\lesssim M^{1/r+\delta}
 (\|f(x,\cdot)\|_r+M^{-1}\|\partial_t f(x,\cdot)\|_r).
\]
For $r=q$ apply this to $\zeta\cos(tD)g_M$ with \eqref{freeglobal}, even reflection and $L^q(B)\subset L^2(B)$.
For $r=2$ use $\zeta\cos(t\sqrt{H_{W_j}})g_M$ and Bernstein ($2n/(n-2)=\infty$ for $n=2$),
\[
 \|\sqrt{H_{W_j}}g_M\|_2^2\le\|\nabla g_M\|_2^2
 +\|W_j\|_{n/2}\|g_M\|_{2n/(n-2)}^2\lesssim M^2\|g_M\|_2^2 ,
\]
so the spectral theorem controls the derivative and also gives \eqref{dy2}
at $r=2$.

Sum in $M$ using $\|g_M\|_r\lesssim\|g\|_r$ and \eqref{freebands} on $B$. Only $M\le N/16$ contributes logarithms. Thus
\begin{align*}
 \|P_N^t(a_+\ind_B\cos(t\sqrt{H_{W_j}})g)\|_{X_q^2}
 &\lesssim_\eps (N^\eps+N^{-1/q}\log(2N))\|g\|_q ,\\
 \Big\|\sum_M P_N^t w_y\Big\|_{L^2_{y,x,t}}
 &\lesssim (N^{-1/2}+N^{-1}\log(2N))\|g\|_2 .
\end{align*}
Reflect and multiply by $m$. Since $m''$ is a finite measure, $|\widehat m|\lesssim\la\lambda\ra^{-2}$.
Separated bands require $|\lambda|\gtrsim\max(K,N)$. The resulting costs for $\gamma=\eps,-1/2$ satisfy
\[
 \sum_{K\le N/16}K^\gamma/N+\sum_{N/16<K<16N}K^\gamma
 +\sum_{K\ge16N}K^{\gamma-1}\lesssim_\eps N^\gamma .
\]
This proves \eqref{dy2} at $q$ and \eqref{dy3}.

Interpolate \eqref{dy1}--\eqref{dy2} in $r$ with an enlarged spatial projection in \eqref{dy1}, testing $C^\delta$ on finitely many rational times and difference quotients.
On $B$ for $t\in\supp\zeta$, Lemma~\ref{formprop} gives
\[
 \ind_B\cos(t\sqrt{H_{W_j}})g
 =\ind_B\cos(t\sqrt{H_j})g
 \longrightarrow \ind_B\cos(t\sqrt H)g\quad(L_x^2).
\]
Domination gives $L^2_{x,t}$ convergence also after $P_N^t$ and on bounded translation sets.
Apply lower semicontinuity and exhaust translations and rational samples.
The H\"older extensions agree at every time by $L^2$ continuity.
\end{proof}

For $g\in L^2$, $|t|\le\ell$, the Hilbert transform with kernel
$\mathrm{pv}(1/\pi t)$ gives
\begin{equation}\label{hil}
 \ind_B\sin(t\sqrt H)g=\mathcal H_t(Lg)(t)
 +\frac{2t}{\pi}\int_{2\ell}^\infty
 \frac{(1-\zeta(v))\ind_B \cos(v\sqrt H)g}{t^2-v^2}\,dv .
\end{equation}
Indeed for $\rho\ge0$,
\[
 \frac1\pi\int_{\eps<|v|<A}\frac{\cos((t-v)\rho)}v\,dv
 =\frac2\pi\sin(t\rho)\int_\eps^A\frac{\sin(v\rho)}v\,dv
 \longrightarrow\sin(t\rho).
\]
The truncations are uniformly bounded. Apply the spectral theorem and pair $v,-v$ in the tail, initially in distributions.
For $v\ge2\ell$, $\|t/(t^2-v^2)\|_{C^1[-\ell,\ell]}\lesssim_\ell v^{-2}$.
Hence the tail is bounded by $C_\ell\|g\|_2$ in $C_t^1L_x^2$, thus also in $L_x^2 C_t^{1/2}$ by Cauchy--Schwarz.
For $f$ of fixed compact support and $t$ in a bounded interval, subtract central values and split at $0<h<1$. For $0<\delta'<\delta$,
\[
 |\mathcal H_tf(t+h)-\mathcal H_tf(t)|
 \lesssim\|f\|_{C^\delta}\left(\int_0^h v^{\delta-1}\,dv+
 h^\delta\int_h^C\frac{dv}v\right)
 \lesssim_{\delta,\delta'}h^{\delta'}\|f\|_{C^\delta}.
\]
Hence $Lg\in L_x^2C_t^\delta$ gives an a.e.\ continuous half-wave representative, also for differences.

For $\operatorname{dist}(E,B)\ge R>2t_0>0$ and $|t|\le t_0$,
finite propagation and the same pairing give
\[
 \ind_B U_t\ind_E=\frac{2it}{\pi}\int_R^\infty
 \frac{\ind_B \cos(v\sqrt H)\ind_E}{t^2-v^2}\,dv .
\]
The preceding kernel bounds and
$L^2$ contractivity of the cosine give
\begin{equation}\label{farL2}
 \|\ind_B U_{\cdot}\ind_E g\|_{C^1([-t_0,t_0];L^2_x)}
 \lesssim_{t_0} R^{-1}\|\ind_E g\|_2 .
\end{equation}

\begin{lemma}\label{energymax}
For $v\in\cD(\sqrt H)$,
\begin{equation}\label{hpunit}
 \|\mathcal M_V v\|_2^2\le\|v\|_2^2+4\|v\|_2\|\sqrt H v\|_2.
\end{equation}
For $f\in L^2$ and $z\in\R^n$,
\begin{equation}\label{localenergyhp}
 \|\mathcal M_V f\|_{L^2(B(z,1))}\lesssim_z\sum_N N^{1/2}\|P_Nf\|_2 .
\end{equation}
If the series converges, $U_tf(x)$ has a representative continuous in $t\in[-1,1]$ for almost every $x$.
If $\sup_z\|V\|_{L^{n/2}(B(z,1))}<\infty$, \eqref{localenergyhp} holds with $B(z,1)$ replaced by $\R^n$.
\end{lemma}

\begin{proof}
For $v\in\cD(\sqrt H)$, $U_\cdot v\in L_x^2H_t^1([-1,1])$. Thus a.e.
\[
 \mathcal M_V v(x)^2\le |v(x)|^2+
 2\int_{-1}^1|U_tv(x)|\,|U_t\sqrt H v(x)|\,dt .
\]
Unitarity gives \eqref{hpunit}. Put $u=P_Nf$, $B_j=B(z,j)$. Translate a fixed smooth cutoff so that $\ind_{B_5}\le\eta\le\ind_{B_6}$. For $n=2$ we read $2n/(n-2)$ as $\infty$ and use $\|u\|_\infty\lesssim N\|u\|_2$. By Bernstein, \eqref{hpunit} and \eqref{farL2},
\[
 \begin{aligned}
 \|\sqrt H(\eta u)\|_2^2
 &\le\|\nabla(\eta u)\|_2^2+\|V\|_{L^{n/2}(B_6)}\|u\|_{2n/(n-2)}^2
 \lesssim_z N^2\|u\|_2^2,\\
 \|U_\cdot u\|_{L^2(B_1;C[-1,1])}
 &\le\|\mathcal M_V(\eta u)\|_2+
 \|U_\cdot((1-\eta)u)\|_{L^2(B_1;C[-1,1])}
 \lesssim_z (N^{1/2}+1)\|u\|_2 .
 \end{aligned}
\]
Sum in $N$. The sum converges uniformly in time a.e.\ if the right side of \eqref{localenergyhp} is finite, with value $U_tf$ at each fixed $t$ by $L^2$ convergence.

Under the uniform local bound on $V$, cover $\R^n$ by balls $B$ of radius $N^{-1}$ with bounded overlap of doubles. For $u=P_Nf$ and integer $m>n/2$, H\"older, scaled Sobolev embedding and Bernstein give
\[
 \int |V||u|^2\lesssim N^{2-n}\sum_B\|u\|_{L^\infty(B)}^2
 \lesssim N^2\sum_{|\alpha|\le m}N^{-2|\alpha|}
 \|\partial^\alpha u\|_2^2\lesssim N^2\|u\|_2^2 .
\]
The middle estimate gives form approximation by $H^m$ density of $C_c^\infty$. Sum \eqref{hpunit} over bands.
\end{proof}

\begin{lemma}\label{randseries}
Let $\sum_j\|f_j\|_2<\infty$ and let $\theta_j$ be independent and
uniform on $[-1,1]$. If for every $T>0$
\[
 \sup_j\sup_{t\in\Q\cap(0,T)}|U_tf_j(x)|=\infty\quad\text{a.e.},
\]
then almost surely $\sum_j\theta_j f_j$ satisfies \eqref{bad}.
The same coefficients work for countably many such sequences.
\end{lemma}

\begin{proof}
For $t\in\Q$, $\|\sum_j|U_tf_j|\|_2\le\sum_j\|f_j\|_2$. Fix $x$ with absolute convergence and the asserted unboundedness, and put $I_k=\Q\cap(0,1/k)$, $S_t=\sum_j\theta_jU_tf_j(x)$. Conditioning on all but $\theta_j$ and using the disk diameter gives
\[
 \mathbb P\Big(\sup_{t\in I_k}|S_t|\le h\Big)
 \le \inf_{t\in I_k}\mathbb P(|S_t|\le h)
 \le\frac{h}{\sup_{j,\,t\in I_k}|U_tf_j(x)|}=0 .
\]
Apply Fubini and intersect over integers $h,k\ge1$ and all given sequences.
\end{proof}

For the heat estimates write
$B_R=B(0,R)$, $P_u=e^{-uH}$, $A_0=\int_0^1P_u\,du$.
Extend positive operators by the same increasing truncations. For $s>0$ the spectral theorem gives
\[
 M_s=\int_0^\infty w_s(u)P_u\,du,\qquad
 w_s(u)=\frac{e^{-u}u^{s/2-1}}{\Gamma(s/2)} .
\]

\begin{lemma}\label{heatwave}
If $\operatorname{dist}(K,E)=l>0$, then for $u>0$
\begin{equation}\label{offcrit}
 \|\ind_K P_u\ind_E\|_{2\to2}\le(\pi u)^{-1/2}
 \int_l^\infty e^{-v^2/(4u)}\,dv\lesssim e^{-l^2/(8u)} .
\end{equation}
For $|t|\le t_0$ and $l>4(1+t_0)$,
\begin{equation}\label{tailsigned}
 \ind_K U_t\ind_E
 =\frac{-it}{2\sqrt\pi}\int_0^\infty
 e^{t^2/(4u)}\ind_K P_u\ind_E\,\frac{du}{u^{3/2}} .
\end{equation}
\end{lemma}

\begin{proof}
Fourier inversion of the Gaussian and finite propagation give \eqref{offcrit} (see also \cite{CS,Davies}). To prove \eqref{tailsigned}, replace $-it$ by $z>0$ and $t^2$ by $-z^2$ in the integral.
The Gaussian integral and spectral calculus give $\ind_K e^{-z\sqrt H}\ind_E$.
By \eqref{offcrit} the integral is holomorphic for $|z|<l/2$.
Continue through $\Re z>0$ and take the strong limit at $-it$.
\end{proof}

\subsection{Lemmas for Theorems~\ref{maincrit} and~\ref{signed}}\label{firstlemmas}

Assume \eqref{base} and write $A=\sqrt H$, $D_r=n(1/r-1/2)$.

\begin{lemma}\label{specnear}
For $\eta\in C_c^\infty$, $0<\eps<1/2$ and $u\in\cD(\sqrt H)$,
\begin{equation}\label{formloccrit}
 \|\eta u\|_{H^{1-\eps}}\lesssim_{\eta,\eps}\|(1+H)^{1/2}u\|_2 .
\end{equation}
Let $1\le p<2$, $s>a(p)$ and $1/2<\kappa<s-D_p$. At $p=1$ assume
\eqref{smalltest} on every ball for bounded, compactly supported $g\ge0$.
Then for compact $K$ and $g\in L^p$,
\[
 \|(1+H)^{\kappa/2}M_s(\ind_Kg)\|_2\lesssim_{K,p,s,\kappa}\|g\|_p .
\]
\end{lemma}

\begin{proof}
Choose open cubes $D_1,D_2$ with $K\cup\supp\eta\Subset D_1\Subset D_2$. For the $V_j$ of Lemma~\ref{formprop} we have, uniformly for large $j$,
\begin{equation}\label{specemb}
 \|u\|_r^2\lesssim_r h_j[u]+\|u\|_2^2,\qquad
 u\in H^1_0(D_2),\quad 2\le r<\infty,\quad(n-2)r\le2n .
\end{equation}
For $n\ge3$, $V_j\to V$ in $L^{n/2}(D_2)$. Splitting at height $C_\eps$ and using Sobolev gives
\[
 \int |V_j||u|^2
 \le C_\eps\|u\|_2^2+\eps\|u\|_{2n/(n-2)}^2
 \le C_\eps\|u\|_2^2+\tfrac12\|\nabla u\|_2^2 .
\]
This gives \eqref{specemb}. For $n=2$, $r>2$, take $l=2r/(2+r)$. On a small ball $E$, for $w\in C_c^\infty(E)$,
\[
 \|w\|_r\lesssim_l\|\nabla w\|_l
 \le |E|^{1/r}\|(\nabla-F_j)w\|_2+\|F_j\|_{L^2(E)}\|w\|_r .
\]
The logarithmic cutoffs before Lemma~\ref{transferbands} allow uniform absorption on small balls. A finite partition on $\overline{D_2}$, the product rule and $\|(\nabla-F_j)u\|_2^2=h_j[u]$ give \eqref{specemb} by density.

On the form core we have $\|(\nabla-F)(\eta u)\|_2^2\le h[\eta u]\lesssim h[u]+\|u\|_2^2$.
Thus the proof of \eqref{specemb} with $V,F$ controls $\|\eta u\|_{H^1}$ for $n\ge3$ and $\|\eta u\|_{W^{1,l}}$ for $n=2$, $1<l<2$. In the latter case use Hausdorff--Young with $2/l-1<\eps$,
\[
 \|\eta u\|_{H^{1-\eps}}\lesssim
 \|\la\xi\ra^{-\eps}\|_{2l/(2-l)}\|\eta u\|_{W^{1,l}} .
\]
Density gives \eqref{formloccrit}.

Let $v_j>0$ be the $L^2$-normalized first Dirichlet eigenfunction on $D_2$. Testing with a fixed bump gives $0\le\lambda_j\le C$. We claim
\begin{equation}\label{specweight}
 \|v_j\|_{L^r(D_1)}+\|1/v_j\|_{L^r(D_1)}\lesssim_r1
 \qquad(1\le r<\infty).
\end{equation}
By \eqref{specemb}, for some $r>2$ we can choose a cube $D_3$ and $M$ with $D_1\Subset D_3\Subset D_2$ and, uniformly in $j$,
\[
 \int_{D_2\setminus D_3}v_j^2+\int_{\{v_j>M\}}v_j^2
 \le C_r\bigl(|D_2\setminus D_3|^{1-2/r}+M^{2-r}\bigr)\le\tfrac14 .
\]
Since $\|v_j\|_2=1$, for $0<c<M$ with $c^2|D_2|\le1/4$ we get
\[
 E_j=D_3\cap\{c\le v_j\le M\},\qquad
 M^2|E_j|\ge\int_{E_j}v_j^2\ge1-\tfrac14-c^2|D_2|\ge\tfrac12 .
\]
For $b=\log v_j$ use \eqref{log} with $V_j-\lambda_j$ to get
\[
 \int\phi^2|\nabla b|^2\le 2\int|V_j|\phi^2+4\int|\nabla\phi|^2
 \qquad(\phi\in C_c^\infty(D_2;\R)).
\]
Since $|b|\lesssim1$ on $E_j$, Poincar\'e gives
\[
 |b_{D_3}|\lesssim 1+|E_j|^{-1/2}\|b-b_{D_3}\|_{L^2(D_3)}\lesssim1,
 \qquad \|b\|_{H^1(D_3)}\lesssim1 .
\]
For $n=2$, extension to $\R^2$, Hausdorff--Young and the exponential series give
\[
 \|b\|_k\lesssim\|\la\xi\ra^{-1}\|_{2k/(k-2)}\lesssim\sqrt k\quad(k\ge3),
 \qquad
 \int_{D_3}e^{r|b|}\lesssim 1+\sum_{k\ge1}\frac{(Cr\sqrt k)^k}{k!}<\infty .
\]

For $n\ge3$, use a cutoff on a slight dilate of $Q\subset D_3$. By H\"older and Poincar\'e,
\[
 \int_Q|\nabla b|^2\lesssim\ell(Q)^{n-2},\qquad
 \frac1{|Q|}\int_Q|b-b_Q|\le C_1 .
\]
The maximal dyadic subcubes $Q'$ where the average of $|b-b_Q|$ exceeds $2C_1$ satisfy
\[
 \sum_{Q'}|Q'|\le |Q|/2,\qquad |b_{Q'}-b_Q|\le 2^{n+1}C_1 .
\]
Iterating from $D_3$, for small $c_1>0$ we obtain
\[
 |\{x\in D_3:|b-b_{D_3}|>k2^{n+1}C_1\}|\le 2^{-k}|D_3|
 \quad\Longrightarrow\quad \int_{D_3}e^{c_1|b|}\lesssim1 .
\]
For $a\ge1$ or $a<0$, $w=v_j^a$ satisfies
\[
 -\Delta w=a(\lambda_j-V_j)w-a(a-1)w|\nabla b|^2
 \le |a|(C+|V_j|)w .
\]
Test with $\phi^2w$ for a cutoff between $Q\Subset Q'\Subset D_3$. Sobolev and the splitting used in \eqref{specemb} give, with $\rho=n/(n-2)$,
\[
 \|\phi w\|_{2\rho}^2
 \lesssim_a\int (|\nabla\phi|^2+\phi^2(1+|V_j|))w^2,\qquad
 \|v_j^{a\rho}\|_{L^2(Q)}
 \lesssim_{a,\phi}\|v_j^a\|_{L^2(Q')}^\rho .
\]
In the second bound absorb the small $L^{n/2}$ part. Iterate from $a=1,-c_1/2$ on nested cubes down to $D_1$ to get \eqref{specweight}.

Let $L_j$ be the Dirichlet operator on $D_1$ and $d\mu_j=v_j^2dx$. We use the ground state transform \cite{BOP,LSV} and ultracontractivity \cite{DS}.
For $d>n$ and $\beta=2d/(d-2)$ take $r>\beta$ in \eqref{specemb}. By \eqref{specweight}, for $u\in H^1_0(D_1)$,
\[
 \|u/v_j\|_{L^\beta(\mu_j)}
 \le\|u\|_r\|v_j^{2-\beta}\|_{r/(r-\beta)}^{1/\beta}
 \lesssim\|(1+L_j)^{1/2}u\|_2.
\]
By Dirichlet comparison the positive self-adjoint semigroup
\[
 S_j(t)z=v_j^{-1}e^{-t(1+L_j)}(v_jz),\qquad
 S_j(t)1\le e^{-t(1+\lambda_j)}
\]
contracts $L^1(\mu_j)$. With norms in $\mu_j$ and $Y=\|S_j(t)z\|_2^2$, interpolation yields
\[
 Y^{1+2/d}\le\|z\|_1^{4/d}\|S_j(t)z\|_\beta^2
 \lesssim\|z\|_1^{4/d}(-Y'),\qquad
 (Y^{-2/d})'\gtrsim\|z\|_1^{-4/d}\quad(0\ne z\in L^2(\mu_j)).
\]
Here $-Y'=2\|(1+L_j)^{1/2}(v_jS_j(t)z)\|_{L^2(dx)}^2$. Integration and duality give
\[
 \|S_j(t)\|_{L^2(\mu_j)\to L^\infty(\mu_j)}
 =\|S_j(t)\|_{L^1(\mu_j)\to L^2(\mu_j)}\lesssim t^{-d/4}.
\]

Take real even $m\in\cS$ with $m|_{[-2,2]}\ge1$ and $\supp\widehat m\subset(-\delta,\delta)$, $0<\delta<\operatorname{dist}(K,D_1^c)$. By finite propagation, for $N\ge1$ a.e.\ on $K$,
\begin{equation}\label{speccut}
 |m(\sqrt{H_j}/N)f|=|m(\sqrt{L_j}/N)(\ind_{D_1}f)|
 \lesssim_d N^{d/2}v_j\|f\|_2 .
\end{equation}
On $2^{k-1}N<\sqrt{L_j}\le2^kN$ ($k\ge1$) and $\sqrt{L_j}\le N$ ($k=0$), factoring out $e^{-(2^kN)^{-2}(1+L_j)}$ leaves $O_a(2^{-ka})$. Sum with $a>d/2$.
After zero extension take $v_j\rightharpoonup v$ in $L^2$ along a subsequence. Strong resolvent convergence gives $m(\sqrt{H_j}/N)f\to m(A/N)f$ in $L^2$. Testing \eqref{speccut} against nonnegative functions yields
\[
 |m(A/N)f|\lesssim_d N^{d/2}v\|f\|_2\quad\text{a.e. on }K .
\]
Convex lower semicontinuity gives \eqref{specweight} for $v$ ($x^{-r}=+\infty$ for $x\le0$). Dirichlet comparison and strong heat convergence on test functions yield
\begin{equation}\label{survive}
 e^{-uH_j}v_j\ge e^{-u\lambda_j}v_j,\qquad
 e^{-uH}v\ge e^{-Cu}v\quad(u>0).
\end{equation}
Thus $Tv\ge cv$. For $p=1$, \eqref{smalltest} on a ball containing $D_2$ gives
\[
 c\int vg\le\int vTg\lesssim\|v\|_2\|g\|_1,\qquad v\in L^\infty .
\]
On $K$ interpolate between $2$ and $r>p'$ ($r=p'=\infty$ if $p=1$). For $d$ near $n$ and $r$ large,
\[
 \frac1{p'}=\frac{1-\theta}2+\frac\theta r,\qquad
 \frac{d\theta}2<D_p+\eps<s-\kappa .
\]
By duality and dyadic summation, for $g\in L^p\cap L^2$,
\begin{align*}
 \|\ind_{[0,N]}(A)\ind_Kg\|_2
 &\le\|m(A/N)\ind_Kg\|_2\lesssim N^{d\theta/2}\|g\|_p,\\
 \|(1+H)^{\kappa/2}M_s(\ind_Kg)\|_2
 &\lesssim\|g\|_p\sum_N N^{\kappa-s+D_p+\eps}\lesssim\|g\|_p .
\end{align*}
For $g\ge0$ apply this to differences of $\min(g,k)$ on $K$. Positivity identifies the domain norm limit with the monotone limit. Split complex $g$ into four nonnegative parts.
\end{proof}

\begin{lemma}\label{shortlemma}
Write $B_r=B(x_0,r)$, $K=B_R$. Let $0\le h_0\in L^2$ vanish on $B_{R+d}$, $d>0$.
For $b(t)=\int_0^t P_u h_0\,du$,
\begin{equation}\label{shortb}
 \|b(t)\|_{L^2(K)}\le C e^{-cd^2/t}\|A_0h_0\|_{L^2(B_{R+d})},
 \qquad 0<t\le1 ,
\end{equation}
with absolute constants. If $a\in C^1((0,1])$ and $a(u)e^{-cd^2/u}\to0$ as $u\downarrow0$, then, whenever the right side is finite,
\begin{equation}\label{weightibp}
 \left\|\int_0^1 a(u)P_uh_0\,du\right\|_{L^2(K)}
 \lesssim\left(|a(1)|+\int_0^1|a'(u)|e^{-cd^2/u}\,du\right)
 \|A_0h_0\|_{L^2(B_{R+d})}.
\end{equation}
\end{lemma}

\begin{proof}
By spectral calculus $b(t)\in\cD(H)$ and $b'+Hb=h_0$. Test with $\eta^2 b$ for a cutoff between $B_r$ and $B_{r+\sigma}\subset B_{R+d}$, $|\nabla\eta|\lesssim\sigma^{-1}$. Then
\[
 \tfrac12\partial_t\|\eta b\|_2^2+h[\eta b]=\|b\nabla\eta\|_2^2,\qquad
 \|b(t)\|_{L^2(B_r)}^2\lesssim\sigma^{-2}\int_0^t\|b(u)\|_{L^2(B_{r+\sigma})}^2\,du .
\]
Iterate $k$ times with $\sigma=d/k$. Since $0\le b(u)\le A_0h_0$ for $0\le u\le1$,
\[
 \|b(t)\|_{L^2(K)}^2
 \le \left(\frac{Ck^2}{d^2}\right)^k\frac{t^k}{k!}\|A_0h_0\|_{L^2(B_{R+d})}^2
 \le \left(\frac{eCkt}{d^2}\right)^k\|A_0h_0\|_{L^2(B_{R+d})}^2 .
\]
Take $k=\lfloor c_0d^2/t\rfloor$, $eCc_0<1/2$, using monotonicity for $k=0$. This proves \eqref{shortb}.
For \eqref{weightibp} combine \eqref{shortb} with the identity and limit
\[
 \int_\varepsilon^1 a(u)P_uh_0\,du
 =a(1)b(1)-a(\varepsilon)b(\varepsilon)-\int_\varepsilon^1 a'(u)b(u)\,du,\quad
 a(\varepsilon)b(\varepsilon)\to0\ \text{in }L^2(K).\qedhere
\]
\end{proof}

\section{Proof of Theorem~\ref{maincrit}}\label{nonnegative}

\subsection{Sufficiency}\label{sufficiency}

We first prove the local estimate used also in Theorem~\ref{signed}. Assume \eqref{base}, $s>a(p)$ and $S=J^{-s}$ or $M_s$. Suppose that on each bounded ball $K$,
\begin{equation}\label{localheat}
 \|Sg\|_{L^2(K)}+\|A_0Sg\|_{L^2(K)}+\|TSg\|_{L^2(K)}
 \lesssim_K\|g\|_p,\qquad g\in L^p .
\end{equation}
For $M_s$ at $p=1$ assume also \eqref{smalltest} as in Lemma~\ref{specnear}.

Fix $t_0>0$, $B_R\supset K$ and $d>4(1+t_0)$ with $cd^2>1+t_0^2$ in \eqref{weightibp}.
For $0\le h_0\in L^2$ vanishing on $B_{R+d}$, differentiate \eqref{tailsigned} on $B_R$. For $|t|\le t_0$ put
\[
 a(u)=u^{-3/2}\partial_t^j(te^{t^2/(4u)}),\quad j=0,1,\qquad
 |a'(u)|\lesssim_{t_0}u^{-5}e^{t_0^2/(4u)}\quad(0<u\le1).
\]
By \eqref{weightibp} on $(0,1]$ and $|a(u)|\lesssim_{t_0}u^{-3/2}$ on $[1,\infty)$,
\begin{equation}\label{jointtail}
 \|U_{\cdot}h_0\|_{C^1([-t_0,t_0];L^2(K))}
 \lesssim_{t_0}\|A_0h_0\|_{L^2(B_{R+d})}+\|Th_0\|_{L^2(K)} .
\end{equation}
Apply \eqref{jointtail} to the four nonnegative parts of $\ind_{B_{m'}\setminus B_m}Sg$, $m'>m>R+d$. By \eqref{localheat} and domination,
\[
 \|U_\cdot(\ind_{B_{m'}\setminus B_m}Sg)\|_{C^1([-t_0,t_0];L^2(K))}
 \lesssim_{t_0}\sum_{F\in\{A_0,T\}}\|F(\ind_{B_m^c}S|g|)\|_{L^2(B_{R+d})}\longrightarrow0 .
\]
Thus \eqref{truncate} converges in $C([-t_0,t_0];L^2(K))$.

For each bounded ball $B$ we shall find $0<\tau_B\le1$, with $\tau_B=1$ for $p\le2$, such that
\begin{equation}\label{locpath}
 \|U_{\cdot}Sg\|_{L^2(B;C[-\tau_B,\tau_B])}\lesssim_B\|g\|_p,\qquad g\in L^p .
\end{equation}
For $J^{-s}g\in L^2$ we can omit \eqref{localheat} at the cost of adding $C_B\|J^{-s}g\|_2$ on the right.

Write $B=B(x_0,\ell)$, $\tau=\tau_B$. Take $\ell=\tau=1$ if $p\le2$, and $\tau=\ell/8$ with $\ell$ as in Lemma~\ref{transferbands} otherwise.
For $p\le2$, Lemma~\ref{energymax} and Bernstein give
\[
 \|U_{\cdot}J^{-s}g\|_{L^2(B;C[-1,1])}
 \lesssim_B \sum_N N^{1/2}\|P_N J^{-s}g\|_2
 \lesssim\|g\|_p\sum_N N^{1/2+D_p-s}.
\]
Since $1/2+D_p<s$, the series converges. In the remaining cases write
\[
 Sg=Sg_0+\eta Sg_1+(1-\eta)Sg_1,\qquad
 g_0=\ind_{8B}g,\quad g_1=g-g_0 ,
\]
where $\eta$ is smooth and $\ind_{4B}\le\eta\le\ind_{5B}$.
For $M_sg_0$ take $\kappa>1/2$, $u\in\cD((1+H)^{\kappa/2})$ and $\chi\in C_c^\infty(\R)$ equal to one on $[-1,1]$.
Since $\|\la\lambda\ra^\kappa\widehat\chi(\lambda+\rho)\|_{L^2_\lambda}\lesssim_{\chi,\kappa}\la\rho\ra^\kappa$, Sobolev embedding and spectral calculus give
\begin{equation}\label{spectral}
 \|U_{\cdot}u\|_{L_x^2 C[-1,1]}
 \lesssim_\kappa\|\chi(t)U_tu\|_{L_x^2 H_t^\kappa}
 \lesssim_{\chi,\kappa}\|(1+H)^{\kappa/2}u\|_2 .
\end{equation}
For $p\le2$ take $1/2<\kappa<s-D_p$. By Lemma~\ref{specnear} (spectral calculus for $p=2$),
\[
 \|U_{\cdot}M_sg_0\|_{L^2_x C[-1,1]}
 \lesssim\|M_{s-\kappa}g_0\|_2\lesssim_B\|g\|_p .
\]
For $p>2$ use $\zeta,L$ from Lemma~\ref{transferbands}. For any $s>0$ and $h\in L^2$, Gaussian integration and spectral calculus give
\begin{equation}\label{timeconv}
 \cos(t\sqrt H)M_s h=(k_s*[\cos(\cdot\sqrt H)h])(t),\qquad
 k_s(v)=\frac{\int_0^\infty e^{-u-v^2/(4u)}u^{(s-3)/2}\,du}
 {2\sqrt\pi\,\Gamma(s/2)} .
\end{equation}
Both Bessel kernels are smooth off zero with exponential decay of all derivatives. For $|t|<\ell$ and $\zeta(v)\ne1$ we have $|t-v|\ge\ell$. Integration by parts gives
\[
 \sup_{|t|<\ell}\left|\int_{\R}(1-\zeta(v))\partial_t^j k_s(t-v)\cos(v\rho)\,dv\right|
 \lesssim\la\rho\ra^{-s},\qquad j=0,1 .
\]
The spectral theorem therefore gives, including for $V=0$,
\[
 \|\cos(t\sqrt H) M_s h-k_s*[\zeta(\cdot)\cos(\cdot\sqrt H)h]\|_{C^1((-\ell,\ell);L_x^2)}
 \lesssim\|M_s h\|_2 .
\]
Take $r=\min(p,q)$, $1/r+\delta+\eps<s$. The two localized Bessel kernels have $L^1$ norm $O(N^{-s})$ by dilation. By \eqref{dy1}, \eqref{dy2} and Bernstein,
\[
 \|LJ^{-s}g_0\|_{L_x^2C_t^\delta}
 +\|k_s*Lg_0\|_{L_x^2C_t^\delta}
 \lesssim\|g_0\|_r\sum_N N^{1/r+\delta+\eps-s}
 \lesssim_B\|g\|_p .
\]
Apply \eqref{timeconv} with $\zeta$ and \eqref{hil} with $\zeta(4t)$. Since $\|g_0\|_2\lesssim_B\|g\|_p$, the tails satisfy the same bound.

To estimate $\eta Sg_1$, suppose $f\ge0$ vanishes on a bounded open set $O$ and $M_sf\in L^2_{\loc}$. For $\eta\in C_c^\infty(O)$ we have
\begin{equation}\label{specen}
 \|(1+H)^{1/2}(\eta M_sf)\|_2
 \lesssim_{s,\eta,O}\|M_sf\|_{L^2(O)} .
\end{equation}
First let $f\in L^2$. On concentric balls $B_r\subset B_R\Subset O$ of arbitrary center and $R\le1$, split $A_0f=b(t)+\int_t^1P_vf\,dv$ as in Lemma~\ref{shortlemma}.
For $0<\lambda<1$ use \eqref{shortb} and $1\lesssim_s t^{-s/2}w_s(v)$ on $[t,1]$ to obtain
\[
 \begin{aligned}
 X&=\sup_{0<r<R}(R-r)^s\|A_0f\|_{L^2(B_r)},\qquad
 d=(R-r)/2,\quad t=\lambda d^2,\\
 \|A_0f\|_{L^2(B_r)}
 &\le Ce^{-c/\lambda}\|A_0f\|_{L^2(B_{r+d})}
   +C_s t^{-s/2}\|M_sf\|_{L^2(B_R)} .
 \end{aligned}
\]
Choose $\lambda$ with $2^sCe^{-c/\lambda}<1/2$. Since $X<\infty$,
\[
 X\le\tfrac12 X+C_{s,\lambda}\|M_sf\|_{L^2(B_R)},\qquad
 \|A_0f\|_{L^2(B_{R/2})}\lesssim_s R^{-s}\|M_sf\|_{L^2(B_R)} .
\]
Cover $\supp\eta$ by finitely many such $B_{R/4}$. For $z_\eps=\int_\eps^\infty w_s(t)P_tf\,dt\in\cD(H)$,
\[
 Hz_\eps=w_s(\eps)P_\eps f+\int_\eps^\infty w_s'(t)P_tf\,dt .
\]
On each $B_{R/4}$ the first term tends to zero in $L^2$ by \eqref{offcrit}. Apply \eqref{weightibp} with $a=w_s'$ and outer ball $B_{R/2}$ to the limit over $(0,1]$. Here
\[
 |w_s''(t)|\lesssim_s t^{s/2-3}\quad(0<t\le1),\qquad
 |w_s'(t)|\lesssim_s w_s(t)\quad(t\ge1).
\]
Since $0\le z_\eps\le M_sf$, we obtain
\[
 h[\eta z_\eps]=\Re\la Hz_\eps,|\eta|^2z_\eps\ra+\|z_\eps\nabla\eta\|_2^2
 \lesssim\|M_sf\|_{L^2(O)}^2+o(1).
\]
The identity extends by density from the form core by the cutoff bound following \eqref{log}. Apply form lower semicontinuity first as $\eps\downarrow0$, then along bounded compact truncations increasing to $f$. Their images converge in $L^2(O)$ by domination. The constants are invariant under joint translations of $O,\eta$.

Apply \eqref{specen} on $6B$ to the four nonnegative parts of $g_1$. For $J^{-s}$ use Bessel kernel decay. By \eqref{localheat},
\[
 \|\eta J^{-s}g_1\|_{H^1}\lesssim_B\|g\|_p\quad(p>2),\qquad
 \|(1+H)^{1/2}(\eta M_sg_1)\|_2
 \lesssim_B\|M_s|g_1|\|_{L^2(6B)}\lesssim_B\|g\|_p .
\]
Apply Lemma~\ref{energymax} and Cauchy--Schwarz to the first, and \eqref{spectral} with $\kappa=1$ to the second.
Finally, $1-\eta=0$ on $4B$. By \eqref{farL2} on the bounded part and \eqref{jointtail} on the distant tail dominated by $S|g_1|$,
\[
 \|U_{\cdot}((1-\eta)Sg_1)\|_{C^1([-\tau,\tau];L^2(B))}
 \lesssim_B \|g\|_p .
\]
Integrate in time. If $J^{-s}g\in L^2$ and $p>2$, use \eqref{farL2} alone with
$\|(1-\eta)J^{-s}g_1\|_2\le\|J^{-s}g\|_2+\|g_0\|_2$.
On a finite cover of the closed ball take the least $\tau$. The representatives agree a.e.\ on overlaps at rational times, hence at all times by continuity.

Assume \eqref{gauss}, which holds for $V\ge0$ by Lemma~\ref{formprop}.
For $p>2$, Young's inequality bounds $S,A_0,T$ on $L^p$, hence \eqref{localheat} by H\"older.
For $p\le2$, $\|P_u\|_{p\to2}\lesssim u^{-D_p/2}$ gives, for $\rho>D_p$,
\[
 \|M_\rho\|_{p\to2}+\|T\|_{p\to2}
 \lesssim_\rho\int_0^\infty e^{-u}u^{(\rho-D_p)/2-1}\,du
 +\int_1^\infty u^{-(3+D_p)/2}\,du<\infty .
\]
This gives \eqref{smalltest}. Take $\rho=s$ (and $V=0$ for $J^{-s}$). The $L^2$ bounds for $A_0,T$ give \eqref{localheat}, so \eqref{locpath} yields the local bound and \eqref{target} on each $B(0,j)$.

For bounded $g\ge0$ of compact support, $p\le2$ and $1/2<\kappa<s-D_p$, \eqref{spectral} gives
\[
 \|\mathcal M_V M_sg\|_2\lesssim\|M_{s-\kappa}g\|_2\lesssim\|g\|_p .
\]
Set $Q_j=j+[0,1)^n$, $g_j=\ind_{Q_j}g$, $j\in\mathbb Z^n$.
Writing $R=|j-k|$, we claim
\[
 \|\mathcal M_V M_sg_j\|_{L^2(Q_k)}
 \lesssim(1+R)^{-n-1}\|g_j\|_p .
\]
The preceding bound handles bounded $R$. Take $L>8$ with $cL^2>1$ in \eqref{gauss} and $R>10(L+\sqrt n)$.
For $u=M_sg_j$, \eqref{gauss} gives $\|u\|_1\lesssim\|g_j\|_1$ and $|u(x)|\lesssim e^{-c'd}\|g_j\|_1$ if $d=\operatorname{dist}(x,Q_j)\ge1$, using $v+c|x-y|^2/v\ge2\sqrt c|x-y|$ in half the exponent.
Translate a fixed smooth cutoff $0\le\eta\le1$ equal to one within distance $L$ of $Q_k$ and zero beyond $2L$. By \eqref{spectral} and \eqref{specen} on the $3L$-neighborhood of $Q_k$,
\[
 \|\mathcal M_V(\eta u)\|_2\lesssim\|(1+H)^{1/2}\eta u\|_2
 \lesssim e^{-c'R}\|g_j\|_p .
\]
For $x\in Q_k$, \eqref{tailsigned} and \eqref{gauss} give
\[
 \begin{aligned}
 \mathcal M_V((1-\eta)u)(x)
 &\lesssim \int_{|x-y|\ge L}|u(y)|\int_0^\infty
 v^{-(n+3)/2}e^{-c|x-y|^2/(2v)}\,dv\,dy\\
 &\lesssim\int(1+|x-y|)^{-n-1}|u(y)|\,dy
 \lesssim (1+R)^{-n-1}\|g_j\|_p .
 \end{aligned}
\]
The last step uses $\|u\|_1\lesssim\|g_j\|_1$ on $|x-y|\ge R/2$ and exponential kernel decay elsewhere.
Since $|Q_k|=1$ and $p\le2$, discrete Young's inequality gives
\[
 \|\mathcal M_V M_sg\|_p
 \lesssim \|(1+|j|)^{-n-1}\|_{\ell^1_j}
 \bigg(\sum_j\|g_j\|_p^p\bigg)^{1/p}\lesssim\|g\|_p .
\]
Split into four nonnegative parts and truncate. The global $L^2$ bound gives convergence of the maximal functions in $L^2$, hence the $L^p$ bound by Fatou along a subsequence.

\subsection{Necessity}\label{necessity}

To prove (iii), we first take $V=0$ and $s=a(p)$. Write $m=n-1$, $\nu=m/2$ and $\vartheta=1/q=m/(2n)$.
For each $1\le p\le\infty$ we construct a real $g\in L^p$ such that
\[
 f=J^{-s}g\in L_s^p\cap H^\vartheta,\qquad
 \limsup_{\substack{t\downarrow0\\t\in\Q}}|e^{itD}f(x)|=\infty
 \quad\text{for almost every }x\in\R^n.
\]
For $2<p<q$ we take $g\in L^2\cap L^p$. A single $g\in L^1\cap C_0$ will work for all $p\ge q$,
where $C_0$ denotes the continuous functions vanishing at infinity.
To this end, we equip the real Schwartz functions with the norm
\[
 \|f\|_X=
 \begin{cases}
 \|J^sf\|_p+\|f\|_{H^\vartheta},&p\le2,\\
 \|J^sf\|_p+\|J^sf\|_2,&2<p<q,\\
 \|J^{\vartheta}f\|_1+\|J^{\vartheta}f\|_\infty,&p\ge q .
 \end{cases}
\]
Since $s\ge \vartheta$, interpolation gives $\|f\|_{H^\vartheta}\lesssim\|f\|_X$.
Absolutely summable series in $X$ have the required limits in $\cS'$.
For each $T=1/j$ it suffices to find a bounded cube $C$, $\eta>0$ and,
for arbitrarily large $h$, a function $f$ of $X$ norm at most one with
\begin{equation}\label{testbad}
 |E|\ge\eta,\qquad E=\{x\in C:\sup_{0<t<T}|e^{itD}f(x)|>h\}.
\end{equation}
Take $I=[-j,j]^n$, a cube $D_0\supset I-C$, $L$ large and $h>j2^jL$.
Independent uniform shifts $y_l\in D_0$ satisfy
\[
 \mathbb E\Big|I\setminus\bigcup_{l=1}^L(E+y_l)\Big|
 =|I|(1-|E|/|D_0|)^L\le |I|(1-\eta/|D_0|)^L<2^{-j}.
\]
Fix shifts with this bound. By Borel--Cantelli and time continuity, for a.e.\ $x$ and all large $j$,
\[
 f_{jl}=\frac{2^{-j}}{L}f(\cdot-y_l),\qquad
 \sum_l\|f_{jl}\|_X\le2^{-j},\qquad
 \max_l\sup_{t\in\Q\cap(0,1/j)}|e^{itD}f_{jl}(x)|>j .
\]
Apply Lemma~\ref{randseries} with $V=0$.

For $p\le2$, $s=n/p-\nu$. Uniformly for $r=|x|$ in compact subintervals of $(0,T)$ and fixed $h\in C_c^\infty(0,\infty)$,
\begin{equation}\label{frontbad}
 e^{irD}J^{-s}h(D/N)\delta_0(x)
 =c_n e^{i\pi m/4}r^{-\nu}N^{\nu+1-s}
 \left(\int_0^\infty h(u)u^{\nu-s}\,du+O(N^{-1})\right),
\end{equation}
where $c_n>0$. For $\xi=Nu\omega$ the phase is $Nu(r+x\cdot\omega)$.
Apply angular stationary phase at $-x/r$ (Hessian $rI$ for $x\cdot\omega$)
and integrate by parts in $u$ against $e^{2iNru}$ at $x/r$.

Take a radially nonincreasing cutoff $\chi\in C_c^\infty(\R^n)$ equal to one near zero, $\widehat\phi=\chi-\chi(2\cdot)$, and put
\[
 J^sf_k=\ind_{\{p=1\}}\check\chi+
 \sum_{j=1}^k a_j2^{jn/p}\phi(2^jx),\qquad
 a_j=\begin{cases}1,&p=1,\\1/j,&1<p\le2.\end{cases}
\]
For $p=1$ this telescopes to $2^{kn}\check\chi(2^kx)$. For $p>1$, split at $j=l$ on $|x|\asymp2^{-l}$, $l\ge0$. For $M>n/p$,
\[
 |J^sf_k|\lesssim\sum_{j\ge1}\frac{2^{jn/p}}{j}(1+2^{j-l})^{-M}
 \lesssim\frac{2^{ln/p}}{1+l},\qquad
 \|J^sf_k\|_p^p\lesssim 1+\sum_{l\ge0}(1+l)^{-p}
\]
by rapid decay for $|x|>1$. Since $n/p-n+\nu+1-s=0$, Plancherel and \eqref{frontbad} give for $1\le p\le2$
\[
 \|f_k\|_{H^\vartheta}\lesssim 1+\sum_{j\ge1}2^{j(\vartheta-1/2)},\qquad
 \Re(e^{-i\pi m/4}e^{irD}f_k(x))=c r^{-\nu}\sum_{j=1}^k a_j+O(1),\quad c>0 .
\]
Normalize on a cube inside a fixed annulus to obtain \eqref{testbad}.

For $2<p<q$, $s=1/p$. Take real band-limited Schwartz functions $\psi,\varphi$ with $\psi>0$ near zero and $\varphi$ even, $\varphi(0)=1$, $\supp\widehat\varphi\subset\{1<|\xi_1|<2\}$. Put
\[
 f_k=\sum_{j=1}^k u_j/j,\qquad
 u_j(x)=\psi(x')\varphi(2^jx_1),\qquad
 |J^su_j|\lesssim_M 2^{j/p}\la 2^jx_1\ra^{-M}\la x'\ra^{-M},
\]
the last bound by rescaling $\xi_1$ and integrating by parts. The same sum in dimension one gives
\[
 \|J^sf_k\|_p^p\lesssim 1+\sum_{l\ge0}(1+l)^{-p},\qquad
 \|J^sf_k\|_2\lesssim\sum_{j\ge1}2^{j(1/p-1/2)}/j .
\]
For $t=-x_1$ in a compact subinterval of $(0,T)$, evenness and integration by parts on $\xi_1<0$ (phase $2x_1\xi_1$) yield
\[
 |\xi|-|\xi_1|=\frac{|\xi'|^2}{|\xi|+|\xi_1|}=O(2^{-j})
 \quad(\xi\in\supp\widehat u_j),\qquad
 e^{itD}f_k(x)=\tfrac12\psi(x')\sum_{j=1}^k j^{-1}+O(1).
\]

For $p\ge q$ we prove that for each integer $K\ge1$ there is a real
$g\in C_c^\infty(\R^n)$ supported in $[-3,4]^n$ with $\|g\|_\infty\le1$
and, for $D_*=[1/4,3/4]^n$,
\begin{equation}\label{patchbad}
 \left|\left\{x\in D_*:\sup_{1<t<2}|e^{itD}J^{-\vartheta}g(x)|>c_* K^{1-\vartheta}\right\}\right|
 \ge c'>0,
\end{equation}
with dimensional constants. For $\lambda=T/3$, $f(x)=(J^{-\vartheta}g)(x/\lambda)$,
\[
 e^{itD}f(x)=(e^{i(t/\lambda)D}J^{-\vartheta}g)(x/\lambda),\qquad
 J^{\vartheta}f(x)=(m_\lambda(D)g)(x/\lambda),\qquad
 m_\lambda(\xi)=\frac{\la\xi/\lambda\ra^\vartheta}{\la\xi\ra^\vartheta}.
\]
The order $-2$ symbol $m_\lambda-\lambda^{-\vartheta}$ has dyadic $L^1$ kernel norms $O_\lambda(N^{-2})$ by scaling and integration by parts. Hence $\|f\|_X\le C_\lambda$ uniformly in $K$. On $\lambda D_*$, $f/C_\lambda$ gives \eqref{testbad} with $\eta=c'\lambda^n$ and $h=c_*K^{1-\vartheta}/C_\lambda$.

Fix $\rho=\kappa/K$ with $\kappa>0$ small. At each of $K$ steps take a sufficiently large integer $N$ and put
\[
 \begin{gathered}
 d=N^{-1},\quad A=(\rho N^{-m})^{1/(2n)},\quad L=d/A^2,\quad
 w=d/A,\quad V_*=Lw^m,\quad W_*=dA^m,\\
 W_*/V_*=\rho,\qquad NLN^{-2\vartheta}=\rho^{-1/n},\qquad N^{\nu+1-\vartheta}W_*=\rho^\vartheta .
 \end{gathered}
\]
Given $z\in\R^n$, $e\in\mathbb S^{n-1}$ and $5/4<h<7/4$, take
\[
 Q=\{z+re+v:v\perp e,\ |r|<cL,\ |v|<cw\},\quad
 S=\{z+u\omega:|u-h|<cd,\ |\omega-e|<cA\},
\]
where $\omega$ is a unit vector and $c$ is small. Thus $|Q|\asymp V_*$ and $|S|\asymp W_*$.
For a nonzero real radial $\eta\in C_c^\infty$ and an integer $k>n+2$ put
\[
 B=(-\Delta)^k(\eta*\eta),\quad B_N=N^n B(N\cdot),\quad
 T_tu=e^{itD}J^{-\vartheta}(B_N*u),\quad\gamma=e^{-i\pi m/4}.
\]
Since $\widehat B=|\xi|^{2k}|\widehat\eta|^2$, Plancherel gives
\begin{equation}\label{patchl2}
 \|T_tu\|_2+N^{-1}\|\partial_t T_tu\|_2\lesssim N^{-\vartheta}\|u\|_2 .
\end{equation}
There are fixed $u_\pm\in\R$ such that for $x=z+re+v\in Q$,
$E\subset S$ measurable and $\epsilon=\pm1$,
\begin{equation}\label{patchlow}
 \Re(\gamma T_t(\epsilon\ind_E)(x))\asymp\rho^\vartheta|E|/W_*,
 \qquad t=h-r+du_\epsilon\in(1,2).
\end{equation}
Indeed, with $R=|x-y|\in[1/2,3]$, $N(t-R)$ bounded, the calculation
in \eqref{frontbad} gives uniformly
\[
 \Re(\gamma e^{itD}J^{-\vartheta}B_N(x-y))
 =c_n R^{-\nu}N^{\nu+1-\vartheta}\big(F(N(t-R))+o(1)\big),\quad
 F(a)=\int_0^\infty\widehat B(u)u^{\nu-\vartheta}\cos(au)\,du .
\]
On compact $u$-intervals in $(0,\infty)$ the phase $N(t+R)u$ contributes $o(1)$.
The angular bound $C(1+NRu)^{-\nu}$ majorizes the normalized tails by
$C|\widehat B(u)|u^{\nu-\vartheta}\in L^1$. The even amplitude vanishes at zero and belongs to $W^{2,1}$.
Thus $F\in L^1$, $\int F=0$ and $F(0)>0$. Take $u_+=0$ and $u_-$ with $F(u_-)<0$. For $y=z+u\omega\in S$ put $a=x-z=re+v$. Since $u-a\cdot\omega\gtrsim1$,
\[
 \begin{aligned}
 R-(u-a\cdot\omega)&=\frac{|a-(a\cdot\omega)\omega|^2}{R+u-a\cdot\omega}
 \lesssim (|r|A+|v|)^2,\\
 |R-(h-r)|&\lesssim cd+|r|A^2+|v|A+(|r|A+|v|)^2\lesssim cd
 \end{aligned}
\]
since $LA^2=wA=d$ and $w^2=dL$. Thus $N(t-R)=u_\epsilon+O(c)$. For small fixed $c$, $\epsilon F(N(t-R))\ge\frac12|F(u_\epsilon)|>0$. Integration over $E$ gives \eqref{patchlow} for large $N$.

Lift centers from $\mathbb T^n=\R^n/\mathbb Z^n$ to $[0,1)^n$. Fix $R_B$ with $\supp B\subset B(0,R_B)$ and $\Lambda>4R_B+10$. For large $N$, projection $\pi$ is injective on each box and each $\Lambda d$-enlarged patch, and $\pi(Q)\cap D_*=Q\cap D_*$.

Fix smooth probability densities $\mu_1,\ldots,\mu_K$ with separated supports in a spherical cap. Let $p_0\in C_c^\infty(-1,1)$ be a probability density and put $p_\delta(v)=\delta^{-1}p_0(v/\delta)$. Given a measurable $\tau$ near $3/2$, take independent variables
$x\sim dx\ (x\in\mathbb T^n)$, $v\sim p_\delta\,dv$, $\omega\sim\mu_i\,dS$.
The density of $\pi(x+(\tau(x)+v)\omega)$ is, by polar coordinates,
\[
 D_{i,\delta}(\tau)(y)=\int_{\mathbb T^n}k_{i,\delta}(y-x,\tau(x))\,dx,\quad
 k_{i,\delta}(u,h)=\sum_{a\in\mathbb Z^n}
 \frac{p_\delta(|u+a|-h)}{|u+a|^m}\mu_i\left(\frac{u+a}{|u+a|}\right)
\]
with zero summand for $u+a=0$. Start with $\tau=3/2$, $\delta=1/(32K)$.
At step $j$ assume
\begin{equation}\label{densbad}
 \|D_{i,\delta}(\tau)\|_\infty\le1+(j-1)/K\qquad(j\le i\le K),
\end{equation}
initially by translation invariance. Fix the past. Average over all current samples before selecting one. Put $P=n+4$, $\delta'=N^{-P}$ and take $N$ large so that $\max\{\delta',cL+d\max|u_\pm|\}\le1/(32K)$.
For $1\le l\le M=\lceil V_*^{-1}\rceil$ choose independently
\[
 z_l\sim dz,\quad e_l\sim\mu_j\,dS,\quad v_l\sim p_\delta\,dv,\quad
 \mathbb P(\epsilon_l=\pm1)=1/2,\qquad h_l=\tau(z_l)+v_l .
\]
For the resulting $Q_l,S_l$ let $I(x)=\min\{l:x\in\pi(Q_l)\}$, with $\min\varnothing=0$. Independently draw $v_C\sim p_\delta\,dv$ on each grid cube of side $N^{-2P}$. Use the unique lift $x-z_l\in Q_l-z_l$ on $\pi(Q_l)$. Put
\[
 \tau_l(x)=h_l-(x-z_l)\cdot e_l+du_{\epsilon_l},\qquad
 \tau'(x)=
 \begin{cases}
 \tau_{I(x)}(x), & I(x)>0,\\
 \tau(x)+v_C, & I(x)=0,\ x\in C .
 \end{cases}
\]
Each step increases $\|\tau-3/2\|_\infty$ by at most $1/(16K)$,
so $5/4<h_l<7/4$. Away from finitely many box and grid boundaries
the times are locally affine with gradient of length at most one.

If $y$ lies in the closed $\Lambda d$-neighborhood $S_l^*$ of $\pi(S_l)$ and $z_l=z$, one of $O(1)$ lifts $Y=y-z+a$ satisfies
\[
 \big||Y|-\tau(z)-v_l\big|\lesssim d,\qquad
 \Big|\frac{Y}{|Y|}-e_l\Big|\lesssim A .
\]
Taking density suprema gives uniformly in $y,z$ as $N\to\infty$
\[
 \mathbb P(y\in S_l^*\mid z_l=z)
 \le CW_*(k_{j,\delta}(y-z,\tau(z))+o(1)),\qquad
 \mathbb E\sum_l\ind_{S_l^*}(y)\lesssim\rho .
\]
Indeed, \eqref{densbad} gives $\|D_{j,\delta}(\tau)\|_\infty\le2$, and $MW_*\le2\rho$.
The multiplicity constant is uniform in $K,j$, though $o(1)$ may depend on $\delta$ and the densities.

Fix $i>j$, $y$, and put $Z=D_{i,\delta'}(\tau')(y)$. Since $|Q|$ is independent of $e$, conditional on $I(x)=l>0$,
\[
 e_l\sim\mu_j\,dS,\qquad
 u=x-z_l,\qquad u\mid e_l\ \sim\ |Q|^{-1}\ind_{Q_l-z_l}\,du .
\]
Set $\alpha_0=\mathbb P(I(x)>0)=1-(1-|Q|)^M$. Shift averaging replaces $p_\delta$ by $p_\delta*p_{\delta'}$ in $k_{i,\delta}$, giving $\bar k_i$. With $z=x-u$,
\[
 \begin{aligned}
 \mathbb EZ
 &=\alpha_0\mathbb E_{e,u,\epsilon}\int
 \bar k_i(y-z-u,\tau(z)-u\cdot e+du_\epsilon)\,dz\\
 &\quad+(1-\alpha_0)\int\bar k_i(y-x,\tau(x))\,dx
 =D_{i,\delta}(\tau)(y)+o(1).
 \end{aligned}
\]
Since $|u|\lesssim L$, the $C^1$ bound on $k_{i,\delta}$ gives a uniform error $O_{K,\delta}(L+d+\delta')$.

Let $\F_l$ reveal the first $l$ tuples. On $A_l=\mathbb T^n\setminus\bigcup_{r<l}\pi(Q_r)$ denote the conditional mean of the integrand given $\F_{l-1}$ with tuple $l$ omitted by $R_l$. Selection ignores shifts, so averaging the next selected shift or $v_C$ gives $0\le R_l\le C_{K,\delta}$ uniformly in $\delta'$. Restoring tuple $l$ yields
\[
 \mathbb E(Z\mid\F_l)-\mathbb E(Z\mid\F_{l-1})
 =Z_l-\mathbb E(Z_l\mid\F_{l-1}),\quad
 Z_l=\int_{A_l\cap\pi(Q_l)}\big(k_{i,\delta'}(y-x,\tau_l(x))-R_l(x)\big)\,dx .
\]
For $x=z_l+re_l+v$, $Y=y-x+a$, $|Y|-\tau_l(x)$ is nondecreasing in $r$. Angular separation on each support gives
\[
 \partial_r(|Y|-\tau_l(x))=1-e_l\cdot Y/|Y|\ge c_K>0,\qquad
 \int_{-cL}^{cL}k_{i,\delta'}(y-x,\tau_l(x))\,dr\lesssim_K\|p_{\delta'}\|_1=1.
\]
Thus $|Z_l|\le C_Kw^m+C_{K,\delta}V_*$. Reveal the grid shifts last. Each difference is bounded by $C_KN^P N^{-2Pn}$ by the kernel supremum. The squared bounds sum to
\[
 \Sigma\lesssim_{K,\delta} M(w^m+V_*)^2+N^{2P-2Pn}
 \lesssim_{K,\delta} \frac{w^m}{L}+N^{2P-2Pn},\qquad
 \frac{w^m}{L}=\rho^{(2-m)/(2n)}N^{-(n^2-3)/(2n)} .
\]
Azuma--Hoeffding gives
\[
 \mathbb P(|Z-\mathbb EZ|>1/(3K))\le2\exp(-1/(18K^2\Sigma)).
\]
On a mesh of size $N^{-3P}$ we sum over the grid points and $i>j$, then interpolate using
\[
 2KN^{3Pn}e^{-1/(18K^2\Sigma)}=o(1),\qquad
 N^{-3P}\|\nabla_y Z\|_\infty\lesssim_K N^{-P} .
\]
Here $n^2>3$. For large $N$ the mean and mesh errors are each below $1/(3K)$. Thus \eqref{densbad} persists with probability $1-o(1)$.

Let $\mathcal P$ be the
union of the closed enlarged patches of all earlier steps at their own
scales and $\mathcal P_d$ its closed $\Lambda d$-neighborhood. Put
\[
 E_l=\{y\in S_l:\pi(y)\notin\mathcal P_d\cup\bigcup_{i\ne l}S_i^*\},
 \qquad g_j=\sum_l\epsilon_l B_N*\ind_{E_l}.
\]
Since $\supp B_N\subset B(0,R_Bd)$, all convolution supports are disjoint across and within steps and lie in $[-3,4]^n$. Since $\mathcal P_d\downarrow\mathcal P$, for large $N$ we have
\[
 \Big\|\sum_{i\le j}g_i\Big\|_\infty\le\|B\|_1,\qquad
 \sum_l|S_l^*|\lesssim MW_*\lesssim\rho,\qquad
 |\mathcal P_d|\le|\mathcal P|+\rho\lesssim K\rho .
\]
By independence and the multiplicity bound,
\begin{equation}\label{pairbad}
 \begin{aligned}
 \mathbb E\sum_l\sum_{i\ne l}|S_l\cap\pi^{-1}(S_i^*)|
 &=\sum_l\mathbb E\int_{S_l}\sum_{i\ne l}
 \mathbb P(\pi(y)\in S_i^*)\,dy\lesssim\rho^2,\\
 \mathbb E\sum_l|S_l\setminus E_l|
 &\le\int_{\mathcal P_d}\mathbb E\sum_l\ind_{S_l^*}(y)\,dy
 +O(\rho^2)\lesssim(K+1)\rho^2 .
 \end{aligned}
\end{equation}
The constants in \eqref{pairbad} are uniform in $K,j,\kappa$. The threshold for $N$ may depend on $K,\kappa,\delta$, the densities and the past.

Put $V_G(x,t)=\Re(\gamma e^{itD}J^{-\vartheta}G(x))$. On $D_*$ split $V_{g_j}(\cdot,\tau')=Y+R$, where $Y$ is term $I(x)$ or zero if uncovered.
Before deletion its mean is $\gtrsim\alpha_0\rho^\vartheta\gtrsim\rho^\vartheta$ since $M|Q|\gtrsim1$.
By $|\{I=l\}|\le|Q|$ for $l>0$, \eqref{patchlow} and \eqref{pairbad}, $0\le Y\le C\rho^\vartheta$ and
\[
 \mathbb E\int_{D_*}Y\ge c_1\rho^\vartheta-
 C\rho^\vartheta\frac{V_*}{W_*}\mathbb E\sum_l|S_l\setminus E_l|
 \ge(c_1-C'(K+1)\rho)\rho^\vartheta\ge c_2\rho^\vartheta
\]
for small $\kappa$, with $c_2>0$ independent of $K,\kappa$.

Put $Q_0=\mathbb T^n$, $\tau_0(x)=\tau(x)+v_C$ on $C$. For fixed $x\in D_*$ put $\epsilon_0=0$ and
\[
 \mathcal G_x=\sigma\big((z_l,e_l,v_l)_{l=1}^M,(v_C)_C,\epsilon_{I(x)}\big).
\]
The geometry fixes $I(x)$ and every $E_l$ before signs are drawn. Revealing just $\epsilon_{I(x)}$ (no random sign if $I(x)=0$) fixes $\tau'(x)$ and $Y(x)$. The other signs remain conditionally independent and centered, so
\[
 \mathbb E\big(|R(x)|^2\mid\mathcal G_x\big)
 =\sum_{\substack{1\le l\le M\\ l\ne I(x)}}
 \big[\Re\big(\gamma T_{\tau'(x)}\ind_{E_l}(x)\big)\big]^2 .
\]
Taking expectations and using $D_*\cap\{I=i\}\subset D_*\cap Q_i$ gives
\[
 \mathbb E\|R\|_{L^2(D_*)}^2
 \le\sum_{l=1}^M\sum_{\substack{0\le i\le M\\i\ne l}}
 \mathbb E\int_{D_*\cap Q_i}|T_{\tau_i(x)}\ind_{E_l}(x)|^2\,dx .
\]
For $i>0$ omit $S_i^*$ in defining $E_l$ to obtain an indicator $u_{li}$ independent of tuple $i$. Write
\[
 \ind_{E_l}=u_{li}-\ind_{F_{li}},\qquad
 F_{li}\subset S_l\cap\pi^{-1}(S_i^*)\quad(i>0),\qquad
 u_{l0}=\ind_{E_l},\quad F_{l0}=\varnothing .
\]
Average in $v_i$ (in $v_C$ for $i=0$), then use $\mathbb P(x\in Q_i)=|Q_i|$ on $D_*$ and \eqref{patchl2}. We obtain
\[
 \mathbb E\int_{D_*\cap Q_i}|T_{\tau_i(x)}u_{li}(x)|^2\,dx
 \le\|p_\delta\|_\infty|Q_i|\mathbb E\int_1^2\|T_tu_{li}\|_2^2\,dt
 \lesssim_\delta |Q_i|N^{-2\vartheta}W_* .
\]
Summation gives $O_\delta(N^{-2\vartheta}\rho)$ since $1+M|Q|\lesssim1$. For each interval $J$ of length $O(L)$, integrating $\partial_t|T_tv|^2$ as in \eqref{hpunit} gives
\[
 \Big\|\sup_{t\in J}|T_tv|\Big\|_2^2
 \le\|T_{\inf J}v\|_2^2+2\int_J\|T_tv\|_2\|\partial_tT_tv\|_2\,dt
 \lesssim (1+NL)N^{-2\vartheta}\|v\|_2^2 .
\]
For each sample take $J=\tau_i(z_i)+[-cL,cL]$, $i>0$. Uniformity in $J$ and the first line of \eqref{pairbad} give
\[
 \begin{aligned}
 \sum_l\sum_{i\ne l}\mathbb E\int_{D_*\cap Q_i}|T_{\tau_i(x)}\ind_{F_{li}}(x)|^2\,dx
 &\lesssim \rho^{-1/n}\sum_l\sum_{i\ne l}\mathbb E|F_{li}|
 \lesssim \rho^{2-1/n},\\
 \mathbb E\|R\|_{L^2(D_*)}^2
 &\le C_\delta N^{-2\vartheta}\rho+C\rho^{1+2\vartheta},
 \end{aligned}
\]
where $2-1/n=1+2\vartheta$ and $C$ is independent of $K$.

For $G=\sum_{i<j}g_i$ maintain the bound (initially $G=0$)
\[
 \sup_{x,\,|t-t'|\le2\delta}|V_G(x,t)-V_G(x,t')|\le c_2\rho^\vartheta/100 .
\]
This holds at the next step since Fourier inversion gives
\[
 \delta'\|\partial_t V_{G+g_j}\|_\infty
 \lesssim N^{-P}\left(\|\partial_t V_G\|_\infty+
 \sum_l|E_l|\int|\xi|\,|\widehat B(\xi/N)|\,d\xi\right)
 \lesssim_G N^{-3} .
\]
Off the $O(L)$-neighborhood $\Omega$ of earlier boundaries, $\tau$ is affine from $x$ to its covering centers. Hence
\[
 \begin{aligned}
 |\tau'-\tau|&\le\delta+CL+d\max|u_\pm|\le2\delta\quad(x\notin\Omega),\\
 \|V_G(\cdot,\tau')-V_G(\cdot,\tau)\|_{L^2(D_*)}
 &\le c_2\rho^\vartheta/100+2\|V_G\|_\infty|\Omega|^{1/2}\le c_2\rho^\vartheta/20
 \end{aligned}
\]
for large $N$, as $|\Omega|=o(1)$.

The bound and mean of $Y$, and Chebyshev's inequality for $R$, give
\[
 \mathbb P\left(\int_{D_*}Y\ge c_2\rho^\vartheta/2\right)\ge c_3>0,\qquad
 \mathbb P(\|R\|_{L^2(D_*)}>c_2\rho^\vartheta/10)
 \le C_\delta N^{-2\vartheta}\rho^{1-2\vartheta}+C\rho .
\]
Fix $\kappa$ small enough for the mean bound and $C\kappa<c_3/4$. At each step take $N$ large so that $C_\delta N^{-2\vartheta}\rho^{1-2\vartheta}$ and the failure probability in \eqref{densbad} are each below $c_3/4$. Fix a successful realization. On updating $(\tau,\delta)$ to $(\tau',\delta')$,
\[
 \begin{gathered}
 \Delta_j=V_{G+g_j}(\cdot,\tau')-V_G(\cdot,\tau)
 =Y+R+V_G(\cdot,\tau')-V_G(\cdot,\tau),\\
 \int_{D_*}\Delta_j\ge c_2\rho^\vartheta/4,\qquad \|\Delta_j\|_{L^2(D_*)}\lesssim\rho^\vartheta .
 \end{gathered}
\]
Let $\tau_{\rm end}$ be the last time function and $G=\sum_{j=1}^K g_j$. The increments telescope to $V_{\rm end}=\sum_j\Delta_j=V_G(\cdot,\tau_{\rm end})$. Set $E=\{x\in D_*:V_{\rm end}(x)>c_2K\rho^\vartheta/(8|D_*|)\}$. By Cauchy--Schwarz,
\[
 c_2K\rho^\vartheta/8\le\int_E V_{\rm end}\le|E|^{1/2}\|V_{\rm end}\|_{L^2(D_*)}
 \lesssim |E|^{1/2}K\rho^\vartheta .
\]
Since $K\rho^\vartheta=\kappa^\vartheta K^{1-\vartheta}$, $G/\max(1,\|B\|_1)$ satisfies \eqref{patchbad}.
By \eqref{testbad} and Lemma~\ref{randseries} we obtain the fixed datum $f=J^{-a(p)}g\in H^\vartheta$.
For $p\ge q$ the series $g=\sum_{j,l}\theta_{jl}J^\vartheta f_{jl}$ converges absolutely in $L^1\cap C_0$ by the $X$ bound, so one $g$ suffices.

Assume \eqref{base} and $0\le s\le a(p)$. Write $g_y(x)=g(x-y)$. Take $B,\zeta,L',\delta,\eps$ as in Lemma~\ref{transferbands} and put $h=J^{s-a(p)}g\in L^p$, so $f=J^{-s}h$.
By \eqref{dy4} and by Bernstein with \eqref{dy3}, respectively,
\begin{align*}
 \|L'f_y\|_{L^2_{y,x}C_t^\delta}
 &\lesssim\sum_M M^{\delta+\eps}\|f_M\|_2<\infty
 &&(\delta+\eps<1/q),\\
 \|k_s*L'h_y\|_{L^2_{y,x}C_t^\delta}
 &\lesssim\sum_N N^{1/2+\delta-s}\|P_N^t L'h_y\|_{L^2_{y,x,t}}
 \lesssim\|h\|_2\sum_N N^{\delta+\eps-s}
 &&(\delta+\eps<s).
\end{align*}
The second bound applies for $s>0$ when $h\in L^2$, since
\[
 \|h\|_2\lesssim
 \begin{cases}
  \|g\|_2,&p\ge2,\\
  \|g\|_p,&p<2,\quad s<1/2\quad(a(p)-s>D_p).
 \end{cases}
\]
On bounded translation sets the sums agree with their $L^2$ limits. By \eqref{timeconv} and \eqref{hil} with cutoff $\zeta(4t)$ in the latter, for a.e.\ $(x,y)\in B\times\R^n$,
\[
 \begin{aligned}
 (U_tf_y-e^{itD}f_y)(x)&\in C_t(-\ell/4,\ell/4),\\
 (U_tM_sh_y-e^{itD}f_y)(x)&\in C_t(-\ell/4,\ell/4)
 \qquad(s>0,\ h\in L^2).
 \end{aligned}
\]
Intersect over the countable cover and use $e^{itD}f_y=(e^{itD}f)_y$ at all rational times. This transfers \eqref{bad} in both cases. At $s=0$ the classes coincide. One translation suffices for all $p\ge q$ at $s=1/q$.

For spectral data it remains to consider $1\le p<2$ and $1/2\le s\le a(p)$.
Put $Y=B(0,1)$, $\delta=1/(8n)$ and choose $1\le r\le2$ by
\begin{equation}\label{rlow}
 D_r=s-\tfrac12+\min\{\delta/4,(a(p)-s)/2\}\le s-\tfrac12+\delta/4 .
\end{equation}
For $s=a(p)$ we have $r=p$. Otherwise $0<D_p-D_r<a(p)-s$, so $h\in L^p\cap L^r$ by Young, including $p=1$.

For each compactly supported $b\in L^r$ we claim that for almost every $y\in Y$,
\begin{align}
 &M_s|b_y|\in L^2,\label{msabs}\\
 &\big[t\mapsto (U_tM_s b_y-e^{itD}J^{-s} b_y)(x)\big]
 \in C((-\ell/4,\ell/4))\quad\text{for a.e. }x\in B.\label{mscomp}
\end{align}
The representative agrees with the difference at each fixed time.

First take $b\in L^2\cap L^r$, $\eta\in C_c^\infty$ and $L\ge1$. Put
\[
 \Pi_L=\ind_{[0,2L]}(\sqrt H),\quad e_\xi(x)=e^{ix\cdot\xi},\quad F(\xi)=\|\Pi_L\eta e_\xi\|_2 .
\]
Plancherel in $y$ and Hausdorff--Young give
\[
 \|\Pi_L(\eta b_y)\|_{L^2_{x,y}}
 =(2\pi)^{-n/2}\|\widehat b F\|_2
 \lesssim\|b\|_r\|F\|_{n/D_r}\qquad(n/D_2=\infty).
\]
By $L^2$ approximation it suffices to check the identity for smooth data. For $0<\eps<1/2$ we show, under \eqref{base} alone,
\[
 \|F\|_{L^\infty(E)}+L^{-n/2-\eps}\|F\|_{L^2(E)}
 \lesssim
 \begin{cases}
  1,&E=\R^n,\\
  \min(1,LM^{-1+\eps}),&E=\{|\xi|\sim M\}.
 \end{cases}
\]
Choose $\theta\in C_c^\infty$ equal to one near $\supp\eta$ and a compact $K\supset\supp\theta$. Use the limit of \eqref{speccut} with
\[
 d=n+2\eps,\quad S=m(\sqrt H/L),\quad \supp\widehat m\subset(-a,a),\quad
 0<a<\operatorname{dist}(\supp\eta,\{\theta\ne1\}).
\]
Apply that bound to all finite $\Q+i\Q$ combinations of an orthonormal basis $(e_j)$. Off one null set, duality gives $\sum_j|Se_j|^2\lesssim L^dv^2$ on $K$, hence
\[
 \|S\theta\|_{\mathrm{HS}}^2=\|\bar\theta S\|_{\mathrm{HS}}^2
 =\int_K|\theta|^2\sum_j|Se_j|^2\lesssim L^d\|v\|_2^2 .
\]
Let $P_E$ be the Fourier projection onto $E$. For $E=\R^n$, $\|S\eta P_E\|_{2\to2}+\|F\|_\infty\lesssim1$. On a band $|\xi|\sim M$, $M\ge1$, apply \eqref{formloccrit} to $\bar\eta S$ and $\theta\Pi_L$. By duality and $\|\eta e_\xi\|_{H^{-1+\eps}}\lesssim M^{-1+\eps}$,
\[
 \|S\eta P_E\|_{2\to2}+\|F\|_{L^\infty(E)}\lesssim\min(1,LM^{-1+\eps}) .
\]
Finite propagation gives $\theta S\eta=S\eta$. Since $m\ge1$ on $[-2,2]$, Plancherel yields in both cases
\[
 (2\pi)^{-n/2}\|F\|_{L^2(E)}
 =\|\Pi_L\eta P_E\|_{\mathrm{HS}}
 \le\|S^2\eta P_E\|_{\mathrm{HS}}
 \le\|S\theta\|_{\mathrm{HS}}\|S\eta P_E\|_{2\to2} .
\]
Interpolating on $\R^n$ gives $\|F\|_{n/D_r}\lesssim L^{D_r+\eps}$. Take $\eta=1$ on $\supp b+Y$. For $0<\eps<\delta/12$, dyadic summation for $\sqrt H$ and $D$ yields
\[
 \|M_s b_y\|_{L^2(Y\times\R^n)}+\|J^{-s}b_y\|_{L^2(Y\times\R^n)}
 \lesssim\|b\|_r\sum_L L^{D_r+\eps-s}\lesssim\|b\|_r .
\]

Now take $\eta=1$ near $4B$ by finite propagation. Since
\[
 \|P_N^t(\zeta(t)\cos(t\rho))\|_{L_t^2}\lesssim_k(1+\rho/N)^{-k},
\]
interpolation on the band and spectral decomposition at $2^jN$ give, for $k>D_r+\eps+1$,
\begin{align*}
 \|P_N^t L'[(P_M b)_y]\|_{L^2_{x,t,y}}
 &\lesssim\|b\|_r\sum_{j\ge0}2^{-jk}(2^jN)^{D_r+\eps}
 \min(1,2^jNM^{-1+\eps})\\
 &\lesssim N^{D_r+1+\eps}M^{-1+\eps}\|b\|_r .
\end{align*}
Split smoothly at $K=N^{1+\delta}$. Sum this bound for $M>K$, and apply \eqref{dy3} and Bernstein once below $K$,
\begin{align*}
 \|P_N^tL'[(P_{>K}b)_y]\|_{L^2_{x,t,y}}
 &\lesssim N^{D_r+1+\eps}K^{-1+\eps}\|b\|_r,\\
 \|P_N^tL'[(P_{\le K}b)_y]\|_{L^2_{x,t,y}}
 &\lesssim N^{-1/2+\eps}K^{D_r}\|b\|_r .
\end{align*}
After multiplication by $N^{1/2+\delta/4-s}$ the exponents satisfy, by \eqref{rlow},
\[
 \begin{aligned}
 \tfrac12+\tfrac\delta4-s+D_r-\delta+(2+\delta)\eps
 &\le-\tfrac\delta2+3\eps<0,\\
 \tfrac\delta4-s+(1+\delta)D_r+\eps
 &\le-\tfrac12+\tfrac\delta2+\tfrac1{16}+\eps<0 .
 \end{aligned}
\]
Since $\delta D_r\le1/16$ and $\widehat k_s(\tau)=\la\tau\ra^{-s}$, summing in $N$ controls $k_s*L'b_y$ in $L^2_{x,y}H_t^{1/2+\delta/4}$. Remove $\zeta$ by \eqref{timeconv}, its tail estimate and the mean square bound above to obtain
\[
 \|\cos(t\sqrt H) M_s b_y-\cos(tD) J^{-s}b_y\|_{L^2(Y\times B;H^{1/2+\delta/4}(-\ell,\ell))}
 \lesssim\|b\|_r .
\]

For $b_m=b\ind_{\{|b|\le m\}}$, the mean square estimate on $|b_m|$ and monotone convergence give \eqref{msabs}.
By positivity $|M_s(b-b_m)_y|\le M_s(|b|-|b_m|)_y$, and likewise for $J^{-s}$, so both images converge in $L^2(Y\times\R^n)$ by domination.
The last display applied to $b_m-b_l$ gives convergence also in $L^2(Y\times B;C^\gamma)$ for $0<\gamma<\delta/4$.
Cosine contractivity identifies the limit at rational times, then at every time by $L^2_x$ continuity. Subtract the two identities \eqref{hil} with cutoff $\zeta(4t)$ to obtain \eqref{mscomp}.

For a bounded ball $I$ choose real $\theta\in C_c^\infty$ equal to one on its $3$-neighborhood. Since $s>D_r$, kernel decay gives
\[
 b=\theta h,\qquad f_y-J^{-s}b_y=J^{-s}(h-b)_y\in L^2\cap C^\infty(\overline I)
 \qquad(y\in Y).
\]
After a cutoff near $I$, \eqref{farL2} on the remainder gives a.e.\ continuity of the free evolution of this difference near zero on $I$. Thus $J^{-s}b_y$ inherits free divergence. By \eqref{msabs}--\eqref{mscomp} on a countable cover, some $b_I=b_y$ satisfies
\[
 M_s|b_I|\in L^2,\qquad
 \limsup_{\substack{t\downarrow0\\t\in\Q}}|U_tM_sb_I|=\infty
\quad\text{a.e. on }I .
\]
For $0\le a_j\uparrow a$ let $a_{j,k}=\ind_{B(0,k)}\min(a_j,k)$. By $L^2$ convergence at fixed $k$,
$M_sa=\sup_k\sup_j M_sa_{j,k}=\sup_j M_sa_j$.
Applying this to sums of truncations gives additivity. Set $b_j=b_{B(0,j)}$. For $c_j>0$ and $|\omega_j|\le1$,
\[
 \sum_j c_j(\|b_j\|_p+\|M_s|b_j|\|_2)<\infty
 \ \Longrightarrow\
 M_s\Big(\sum_j\omega_j c_j b_j\Big)=\sum_j\omega_j c_j M_sb_j
\quad\text{in }L^2 .
\]
Choose such $c_j$ and apply Lemma~\ref{randseries} to $(c_jM_sb_j)$ to obtain real coefficients giving \eqref{bad} on $\R^n$.

For either real $L^2$ datum just constructed, \eqref{bad} and continuity of measure give finite sets $F_j\subset(0,1/j)\cap\Q$ such that
\[
 \max F_{j+1}<\min F_j,\qquad
 |\{x\in B_j:\max_{t\in F_j}|U_tf(x)|\le j\}|<2^{-j}.
\]
Order each block decreasingly and apply Borel--Cantelli.\qed

\section{Proof of Theorem~\ref{signed}}\label{proofs}

\subsection{Necessity}\label{signednec}

Section~\ref{necessity} proves (iii) under \eqref{base} alone. Thus $s>a(p)$ is necessary even for real $L^2$ data.

Let $S=J^{-s}$ or $M_s$. For the heat estimates we need only $Sg\in L^2_{\loc}$ and \eqref{truncate} at $t=1$ for all $g\in L^p$. On any bounded ball $K$, positivity gives $\|\ind_K S\|_{p\to2}<\infty$. Otherwise take $g_j\ge0$ with $\|g_j\|_p\le2^{-j}$ and $\|\ind_K Sg_j\|_2\ge j$, contradicting $S(\sum_j g_j)\in L^2_{\loc}$. Uniform boundedness now gives
\[
 \sup_{m\in\mathbb N}\|\ind_K U_1\ind_{B_m}S\|_{p\to2}<\infty .
\]
For bounded, compactly supported $g\ge0$ and $E=B_m\setminus B_{m_0}$ with $\operatorname{dist}(K,B_{m_0}^c)>8$, \eqref{tailsigned} gives
\[
 0\le\ind_K T\ind_E Sg\le2\sqrt\pi\,|\ind_K U_1\ind_E Sg|.
\]
Let $m\to\infty$ and use $\|T\|_{2\to2}\le2$ on $\ind_{B_{m_0}}Sg$. We obtain
\begin{equation}\label{neededheat}
 \|Sg\|_{L^2(K)}+\|TSg\|_{L^2(K)}\lesssim_K\|g\|_p .
\end{equation}
This proves \eqref{criterion} for $S=J^{-s}$ and \eqref{smalltest} for $M_0=I$.
For $s>0$ the weights of $P_v$ in $A_0M_s$ and $TM_s$ satisfy
\[
 \int_{(v-1)_+}^v w_s(u)\,du\lesssim_s w_s(v),\qquad
 \int_0^{v-1}w_s(u)(v-u)^{-3/2}\,du
 \begin{cases}\lesssim_s w_s(v),&1<v<2,\\ \asymp_s v^{-3/2},&v\ge2.\end{cases}
\]
For $v\ge2$ split at $v/2$ for the upper bound and restrict to $u<1$ for the lower bound.
Since $w_s\asymp_s1$ on $[1,2]$, positivity gives
\begin{equation}\label{heatweight}
 A_0M_sg\lesssim_s M_sg,\qquad TM_sg\lesssim_s Tg
 \lesssim_s M_sg+TM_sg .
\end{equation}
Thus \eqref{neededheat} implies \eqref{smalltest}.

\subsection{Sufficiency}\label{signedsuff}

Assume $s>a(p)$ and the heat estimate in (i) whenever required. By positivity and monotone truncation we need only prove \eqref{localheat} for bounded, compactly supported $g\ge0$.

For $2\le p\le\infty$, $s\ge0$ and $S=J^{-s}$ or $M_s$, we first bound the input on $B_R$. If $s>0$ and $l=\operatorname{dist}(K,E)>0$, \eqref{offcrit} and $u/2+l^2/(8u)\ge l/2$ give (with $V=0$ for $J^{-s}$)
\[
 \|\ind_K S\ind_E\|_{2\to2}
 \lesssim_s \int_0^\infty w_s(u)e^{-l^2/(8u)}\,du\lesssim_s e^{-l/2}.
\]
Use $L^2$ contractivity on $B_{2R}$ and sum over $E_r=B_{2r}\setminus B_r$ for $r=2^jR$, $j\ge0$. By H\"older, with $\beta=n/2-n/p$,
\begin{equation}\label{growth}
 \|Sg\|_{L^2(B_R)}
 \lesssim_s\Big(R^\beta+\sum_{j\ge0}e^{-2^jR/2}(2^jR)^\beta\Big)\|g\|_p
 \lesssim_s R^\beta\|g\|_p,\qquad R\ge1 .
\end{equation}
For $s=0$ only the first term is needed. If $K\subset B_{R/2}$, \eqref{offcrit} and \eqref{growth} give
\[
 \begin{aligned}
 \|\ind_K A_0\ind_{E_R}Sg\|_2
 &\lesssim e^{-cR^2}R^{n/2-n/p}\|g\|_p,\\
 \|\ind_K T\ind_{E_R}Sg\|_2
 &\lesssim R^{n/2-n/p}\|g\|_p\int_1^\infty e^{-cR^2/u}u^{-3/2}\,du
 \lesssim R^{n/2-n/p-1}\|g\|_p .
 \end{aligned}
\]
Use $L^2$ boundedness on the inner ball. The first bound is summable in dyadic $R$ for all $p\ge2$, the second for $2\le p<2n/(n-2)$, yielding \eqref{criterion} and \eqref{smalltest} for $S=J^{-s},I$, respectively. For $p\ge2n/(n-2)$ bound $TSg$ by \eqref{criterion} or by \eqref{heatweight} and \eqref{smalltest}. This gives \eqref{localheat}.

For $p<2$, Bernstein gives $\|J^{-s}g\|_2\lesssim\|g\|_p$ since $s>D_p$, so $L^2$ boundedness of $A_0,T$ gives \eqref{localheat}.
By \eqref{heatweight}, \eqref{smalltest} and Lemma~\ref{specnear} it remains to bound $\|M_sg\|_{L^2(B_R)}$ for $g=0$ on $B_{R+3}$.
Put $w=A_0g$ and take $v$ as in \eqref{survive} with $1/v\in L^1(B_{R+3})$.
Since $P_uv=P_tP_{u-t}v\gtrsim P_tv$ for $0\le t\le1\le u\le2$, Cauchy--Schwarz and \eqref{smalltest} give
\[
 \left(\int_{B_{R+3}}\sqrt w\right)^2
 \le\Big(\int_{B_{R+3}}v^{-1}\Big)\int vw
 \lesssim_v\langle v,Tg\rangle\lesssim_v\|g\|_p .
\]
Let $X(r)=\|w\|_{L^2(B_r)}$. For $0<\sigma\le1$ and $r+\sigma\le R+3$
choose a smooth cutoff $\eta$ between $B_r$ and $B_{r+\sigma}$ with
$|\nabla\eta|\lesssim\sigma^{-1}$. Since $Hw=g-P_1g\le0$ on $B_{R+3}$,
\[
 h[\eta w]=\langle Hw,\eta^2w\rangle+\|w\nabla\eta\|_2^2
 \lesssim \sigma^{-2}X(r+\sigma)^2 .
\]
By \eqref{formloccrit} on $B_{R+3}$, Sobolev embedding and interpolation with $L^{1/2}$, for some $m>2$,
\[
 \|w\|_{L^m(B_r)}\lesssim\sigma^{-1}X(r+\sigma),\qquad
 X(r)\lesssim\|g\|_p^{1-\beta}(\sigma^{-1}X(r+\sigma))^\beta,
 \quad \tfrac12=2(1-\beta)+\beta/m .
\]
Iterate at $r_j=R+2-2^{-j}$. Since $X(R+2)<\infty$ and $\sum(j+1)\beta^j<\infty$, $X(R+1)\lesssim\|g\|_p$. Apply \eqref{weightibp} with $a=w_s$, $d=1$, and use $w_s(u)\lesssim_s u^{-3/2}$ for $u\ge1$ to get
\[
 \|M_sg\|_{L^2(B_R)}
 \lesssim_s X(R+1)+\|Tg\|_{L^2(B_R)}\lesssim_{s,R}\|g\|_p .
\]

Thus \eqref{localheat} and Section~\ref{sufficiency} give \eqref{truncate} and \eqref{locpath}, proving (ii) and a.e.\ convergence on each $B(0,j)$.
For $J^{-s}g\in L^2$ use \eqref{locpath} with the extra $L^2$ term and no test. This proves (i).\qed

\medskip
\noindent\hypertarget{signedexamples}{}We now verify the remark following Theorem~\ref{signed}. For $p=\infty$, positivity and $J^{-s}1=1$ reduce both \eqref{criterion} and \eqref{smalltest} to $T1\in L^2_{\loc}$ by monotone approximation. To construct the examples, take $V=\Delta\phi/\phi$ with $\phi>0$. Integration
by parts gives
\begin{equation}\label{groundcrit}
 h[u]=\int\phi^2|\nabla(u/\phi)|^2\,dx,\qquad u\in C_c^\infty .
\end{equation}

We first construct a smooth bounded sign-changing $V$ satisfying \eqref{base} for which
both classes in \eqref{spaces} admit, for every $s\ge0$ and $p\ge2n/(n-2)$,
data $f$ with $\Im U_t(\ind_{B_m}f)\to-\infty$ almost everywhere on
$B_1$ as $m\in\mathbb N$ tends to infinity, for each fixed $0<t\le1$.
Choose $\gamma>1/2$, $\beta>(n-2)/(2n)$ with $\gamma+\beta<1$. Set
$r=|x|$, $L=\log(e+r^2)$ and
\[
 \phi=(1+r^2)^{-n/4}L^{-\gamma},\qquad
 g=(1+r^2)^{-(n-2)/4}L^{-\beta}.
\]
Modify $\phi>0$ smoothly in $B_1$ to have a nondegenerate maximum and minimum there. Then $V$ is smooth, bounded and changes sign.
Since $\partial^\alpha g\in L^p$ for every $\alpha$, $J^s g=J^{s-2k}J^{2k}g\in L^p$ for $2k>s$.
As $\phi\in H^2$, \eqref{groundcrit} and form approximation on each ball give $\ker H=\mathbb C\phi$.

Let $q_u$ be the heat kernel. Comparison with the free kernel times $e^{\pm u\|V\|_\infty}$ and continuity give $q_1(x,\cdot)\in C_x(L^2)$. Strong convergence to the null projection is uniform on compact sets of vectors, hence locally uniformly in $x,y$,
\[
 q_u(x,y)=\la P_{u-2}q_1(x,\cdot),q_1(y,\cdot)\ra
 \longrightarrow\frac{\phi(x)\phi(y)}{\|\phi\|_2^2} .
\]
For $r=|y|\ge R$ large and $u>u_0$ let $w=\phi(y)e^{-r^2/(4(u-u_0))}$. Then
\[
 (\partial_u+H_y)w
 =\frac{w}{u-u_0}\left(\frac n2+y\cdot\nabla\log\phi\right)
 =\frac{w}{u-u_0}\left(\frac{n}{2(1+r^2)}-\frac{2\gamma r^2}{(e+r^2)L}\right)\le0 .
\]
Choose $u_0$ giving a positive lower bound for $q_u$ on $x\in B_1$, $r=R$, $u\ge u_0$. Since $w$ vanishes initially and decays at infinity on bounded time intervals, comparison gives $q_u\gtrsim w$.

Take $f=g$ or $f=M_sg$. The latter belongs to $L^2_{\loc}$ by \eqref{growth} and dominates $c_sg$ by the heat kernel lower bound on $1<u<2$, $|x-y|<1$ for $s>0$. For sufficiently large $R_1>R$, \eqref{tailsigned} gives on $B_1$
\begin{align*}
 -\Im U_t(\ind_{B_m\setminus B_{R_1}}f)(x)
 &\gtrsim_s t\int_{R_1<|y|<m}\phi(y)g(y)
       \int_{2r^2}^{4r^2} u^{-3/2}\,du\,dy\\
 &\asymp t\int_{R_1}^m\frac{dr}{r(\log r)^{\gamma+\beta}}\longrightarrow\infty .
\end{align*}
The omitted term is fixed in $L^2$.

We next fix $1\le p<2$ and construct a smooth sign-changing $V$ satisfying
\eqref{base}, $0\le g\in L^p$ and $0\le h_0\in C_c^\infty$ such that
$\langle M_s(\ind_{B_R}g),h_0\rangle\to\infty$ for every $s>0$.
Fix $n(1-1/p)<b<n/2$, $x_j=10je_1$ and a smooth cutoff $\ind_{[0,1]}\le\theta\le\ind_{[0,1.9]}$ on $[0,\infty)$. For $r=|x-x_j|<2$ set
\[
 \phi(x)=\exp\left(b\int_r^2\frac{v\theta(v)}{v^2+\epsilon_j^2}\,dv\right),
 \qquad 0<\epsilon_j<1/2,\quad j\ge1 .
\]
Elsewhere $\phi=1$. On each ball $\Delta\phi$ is negative at the center and integrates to zero.

Fix $0\ne h_0\in C_c^\infty(B_1)$, $h_0\ge0$, $C=(2n-4b)^{-1}$ and $L=3+9C$.
On $r=3$, $1\le t\le L$, we have $P_th_0\ge c_j>0$ uniformly in all $\epsilon_i$.
The connected complement of the closed balls of radius two contains a smooth bounded connected domain enclosing $\overline B_1$ and $\{r=3\}$. Its free Dirichlet heat flow gives the bound by comparison on large Dirichlet balls, then by form density. The resolvents converge by orthogonal projection in the form norm.

In $r<3$ take $a_j=c_j/L$ and $w=a_j\phi[t-1-C(9-r^2)]_+$.
It is dominated on the parabolic boundary and, wherever positive,
\[
 (\partial_t+H)w=a_j\phi[1-C(2n+4r\partial_r\log\phi)]\le0
 \quad\text{since }r\partial_r\log\phi\ge-b .
\]
Thus $P_t h_0\ge w\gtrsim a_j\epsilon_j^{-b}$ on $r\le\epsilon_j$,
$L-1\le t\le L$. Now choose
\[
 a_j2^{-j}\epsilon_j^{n(1-1/p)-b}\ge1,\qquad
 g=\sum_j2^{-j}\epsilon_j^{-n/p}\ind_{B(x_j,\epsilon_j)}\in L^p .
\]
This is possible since $n(1-1/p)-b<0$. Self-adjointness and integration over $[L-1,L]$ give
\[
 \la M_s(\ind_{B_R}g),h_0\ra
 \gtrsim_s\sum_{10j+1<R}a_j2^{-j}\epsilon_j^{n(1-1/p)-b}
 \longrightarrow\infty .
\]

At $p=1$ we can take a compactly supported sign-changing $V$ satisfying \eqref{base}
and compactly supported $0\le g\in L^1$ with $M_sg\notin L^2_{\loc}$
for all $s>0$.
Take $0<\gamma<1/2$ and $\phi$ radial, smooth off zero, equal to one outside $B_1$. For $0<r=|x|<1/2$ put
\[
 L=\log(e/r),\qquad\phi=L^\gamma,\qquad
 r^2V=-\frac{\gamma(n-2)}L-\frac{\gamma(1-\gamma)}{L^2}.
\]
Thus $V\in L^{n/2}$ even for $n=2$. Since $r^{n-1}\phi',r^{n-1}\phi'/\phi\to0$ at zero, $\int\Delta\phi=0$ and \eqref{groundcrit} holds.

Choose a smooth radial $\psi>0$ in $B_2$, one on $B_1$, $e^{-1/(2-r)}$ just inside $r=2$ and zero beyond.
As $\gamma<1/2$, truncation of $\phi$ followed by mollification approximates $v=\phi\psi\in H^1\cap L^2(|V|dx)$ in both norms.
Zero flux and $\nabla\phi\cdot\nabla\psi=0$ give $Hv=-\Delta\psi\le Cv$ distributionally, hence $v\in\cD(H)$ by form density. Positivity gives $\partial_u(e^{Cu}P_uv)\ge0$, so $P_uv\ge e^{-Cu}v$.
For $g=\ind_{B_{1/2}}r^{-n}L^{-1-\gamma/2}\in L^1$, monotone truncation gives
\[
 \int vM_sg=\int gM_sv\ge(1+C)^{-s/2}\int gv
 \gtrsim_s\int_0^{1/2}L^{-1+\gamma/2}\,\frac{dr}r=\infty .
\]

Finally set $\phi=e^\omega$ with nonconstant real $\omega\in C_c^\infty$. Then $V$ changes sign since $\int\phi V=0$.
By \eqref{groundcrit}, truncation to $[0,1]$ makes the transformed semigroup Markovian, hence contractive on all $L^p(\phi^2dx)$. As $\phi\asymp1$, $P_u$ is uniformly $L^p$ bounded and the Nash inequality (split at frequency $R$ and optimize) holds also for $\phi^2dx$. For the squared $L^2$ norm $Y$ of the transformed flow with unit $L^1$ input, integration gives
\[
 \|v\|_2^{2+4/n}\lesssim\|\nabla v\|_2^2\|v\|_1^{4/n}
 \quad\Longrightarrow\quad Y'\le-cY^{1+2/n}
 \quad\Longrightarrow\quad\|P_u\|_{1\to2}\lesssim u^{-n/4}.
\]
Both tests follow by interpolation for $p\le2$ and local H\"older for $p\ge2$.

\section{Proof of Theorem~\ref{hpthm}}\label{hardy}

\subsection{Sufficiency}\label{hardysuff}

Let $0<p\le1$ and put
\[
 b=n(1/p-1),\qquad d=b+n/2,\qquad
 \sigma=d+\tfrac12=\frac np-\frac{n-1}2,\qquad k=\lfloor b\rfloor+1 .
\]
Classical $(p,2)$ atoms satisfy $\supp a\subset B(z,r)$, $\|a\|_2\le r^{-d}$ and $\int x^\beta a=0$ for $|\beta|<k$ \cite{TW}.
For $\mathcal H_H^p$ take an integer $M>d/2$ and the unweighted atoms of \cite[Definition~3.2]{BD},
\begin{equation}\label{hpoperatoratom}
 a=H^Mv,\quad v\in\cD(H^M),\quad \supp H^jv\subset B(z,r),\quad
 \|H^jv\|_2\le r^{2(M-j)-d}\quad(0\le j\le M).
\end{equation}
The latter atoms lie in $(\ker H)^\perp$. Omitting unit ball factors, take the infimum of the $\ell^p$ coefficient norms over expansions in $\cS'$ and $L^2$, respectively, and complete the latter space.

For dyadic $N\ge1$ retain $P_N$ and put $Q_1=\ind_{[0,2)}(\sqrt H)$, $Q_N=\ind_{[N,2N)}(\sqrt H)$ for $N\ge2$. For classical and spectral atoms, respectively, we have
\begin{equation}\label{hpdyadic}
 \|P_Na\|_2\lesssim r^{-d}\min(1,(Nr)^{k+n/2}),\qquad
 \|Q_Na\|_2\lesssim_M r^{-d}\min(1,(Nr)^{2M}).
\end{equation}
Indeed, cancellation gives $|\widehat a(\xi)|\lesssim(r|\xi|)^kr^{-b}$ and spectral calculus gives $\|Q_Na\|_2\le(2N)^{2M}\|v\|_2$.

We next show that $e^{-uH}$ extends to a bounded injection from $\mathcal H_H^p$ into $L^2$ for every $u>0$. By $\ell^p\subset\ell^1$,
\[
 \|Q_Ng\|_2\lesssim N^d\|g\|_{\mathcal H_H^p},\qquad
 \|e^{-uH}g\|_2^2\lesssim
 \Big(1+\sum_{N\ge2}e^{-2uN^2}N^{2d}\Big)\|g\|_{\mathcal H_H^p}^2 .
\]
Thus the quasi-norm separates points before completion and $e^{-uH}$ extends to the completion for $u>0$.

To prove injectivity take an even $\chi\in\cS$ with
$\chi(0)=1$, $\supp\widehat\chi\subset[-1,1]$. For $S_h=\chi(h\sqrt H)$, $h>0$,
finite propagation gives $\supp S_hH^jv\subset B(z,r+h)$ and
\[
 \|S_hH^jv\|_2\lesssim\min(r^{2M-2j-d},h^{-2j}r^{2M-d})
 \lesssim(r+h)^{2M-2j-d}.
\]
Hence $S_ha$ is a bounded multiple of an atom. Expanding successive differences of geometric approximants gives an $\ell^p$ atomic series for each $g$ in the completion, with absolutely convergent $S_h$-image in $L^2$ and
\[
 \|S_hg\|_{\mathcal H_H^p}+h^d\|S_hg\|_2\lesssim\|g\|_{\mathcal H_H^p}.
\]
For $h<r$, \eqref{hpoperatoratom} gives
\[
 \|S_ha-a\|_{\mathcal H_H^p}\le
 \max_{0\le j\le M}(2r)^{d-2(M-j)}\|(S_h-I)H^jv\|_2\to0
 \qquad(h\downarrow0).
\]
By density $S_hg\to g$. If $e^{-uH}g=0$, then $e^{-uH}S_hg=S_he^{-uH}g=0$ by continuity, hence $S_hg=0$ by $L^2$ injectivity. Letting $h\downarrow0$ gives $g=0$.

For $g\in\mathcal H_H^p$ define
\begin{equation}\label{hprealize}
 M_sg=\lim_{u\downarrow0}(1+H)^{-s/2}e^{-uH}g\quad\text{in }L^2
\end{equation}
whenever this limit exists. Before completion this agrees with the spectral calculus
and, by positivity, with the definition in Section~\ref{intro}.

Now suppose $s\ge\sigma$ and put $R=\max(1,r)$. Since $\min(k+n/2,2M)>d$, splitting the sums in \eqref{hpdyadic} at $Nr=1$ gives
\begin{align}
 \sum_N N^{1/2}\|P_NJ^{-s}a\|_2&\lesssim\sum_N N^{-d}\|P_Na\|_2
 \lesssim R^{-d},\label{atomembhp}\\
 \sum_N N^{1/2}\|Q_NM_sa\|_2&\lesssim\sum_N N^{-d}\|Q_Na\|_2
 \lesssim R^{-d}.\label{hopemb}
\end{align}
Both atomic image series converge absolutely in $L^2$, the first to $J^{-s}g$ by convergence in $\cS'$. The second sum $F$ satisfies $e^{-uH}F=(1+H)^{-s/2}e^{-uH}g$ by density, so $F=M_sg$ by \eqref{hprealize}.

By \eqref{hpunit} on each band and \eqref{hopemb},
\begin{equation}\label{hpoper2}
 \|\mathcal M_V M_sa\|_2\lesssim R^{-d}.
\end{equation}
Together with \eqref{localenergyhp}, \eqref{atomembhp} and $\ell^p\subset\ell^1$, this proves \eqref{hpeuc} and the $L^2$ bound in \eqref{hpoper}.
The continuous band solutions of Lemma~\ref{energymax} thus sum absolutely and uniformly in time a.e., agreeing with $U_tf$ at each fixed time by $L^2$ convergence.

By \eqref{hpoper2} the $L^p$ norm on $B(z,16R)$ is $O(1)$.
For $E_L=\{L\le|x-z|<2L\}$, $L=2^j16R$, $j\ge0$, put
$m_t(\lambda)=\lambda^{2M}\la\lambda\ra^{-s}e^{it|\lambda|}$. Then
\begin{equation}\label{hptailmult}
 |\F_\lambda(\partial_t^i m_t)(u)|\lesssim |u|^{-2M-2}
 \qquad(i=0,1,\quad |t|\le1,\quad |u|\ge2).
\end{equation}
With a smooth even cutoff at scale $A\ge2$, the two branches agree through order $2M$ at zero, so the derivative of order $2M+2$ is locally a finite measure. Away from zero, $2M+3$ integrations by parts against $e^{i(\pm t-u)\lambda}$ leave a uniform integrable majorant $O(|\lambda|^{-2})$ for $|\lambda|\ge1$.
By finite propagation in cosine inversion, \eqref{hptailmult} and $v\in\cD(H^M)$, letting $A\to\infty$ gives
\[
 \|\ind_{E_L}U_\cdot M_sa\|_{C_t^1L_x^2}
 \lesssim\|v\|_2\int_{L/2}^\infty u^{-2M-2}\,du
 \lesssim r^{2M-d}L^{-2M-1}.
\]
By time Sobolev embedding and H\"older,
\[
 \|\mathcal M_VM_sa\|_{L^p(E_L)}\lesssim L^{d-2M-1}r^{2M-d}
 =L^{-1}(r/L)^{2M-d}.
\]
Since $2M>d$, summing $p$th powers over annuli and atoms proves \eqref{hpoper}.

\subsection{Necessity}\label{hardynec}

For (iii) and necessity in (i) we construct two series with common centers, frequencies and coefficients for all $0<p\le1$, $0\le s<\sigma$.
Put $\nu=(n-1)/2$. Dilate a nonnegative radial $\phi\in C_c^\infty(B(0,1))$ toward zero so $\widehat\phi>0$ on $1\le|\xi|\le2$. For nonzero even $0\le m\in C_c^\infty(\{1<|\lambda|<2\})$ put
\[
 h_{N,y}(x)=N^\nu\phi(N(x-y)),\qquad F_{N,y}=m(D/N)h_{N,y},
 \qquad G_{N,y}=m(\sqrt H/N)h_{N,y}.
\]
All three functions are real of $L^2$ norm $O(N^{-1/2})$. For $s\ge0$, dyadic
$N\ge2$ and all centers $y$,
\begin{equation}\label{hpinputs}
 \|J^sF_{N,y}\|_{\mathcal H^p}
 +\|(1+H)^{s/2}G_{N,y}\|_{\mathcal H_H^p}
 \lesssim_{p,s,M} N^{s-\sigma}.
\end{equation}
To estimate the first term, we show that for each fixed $s\ge0$, uniformly on bounded subsets of $\cS$,
\begin{equation}\label{smoothmoment}
 f\in\cS,\qquad \int x^\beta f(x)\,dx=0\quad(|\beta|<k)
 \quad\Longrightarrow\quad J^sf\in\mathcal H^p.
\end{equation}
Indeed $\la\xi\ra^s$ preserves the zero of order $k$.
Let $u_j$ be a smooth truncation of $J^sf$ at radius $2^j$. For $\psi_\beta\in C_c^\infty(B(0,1))$ dual to the monomials put
\[
 v_j=u_j-\sum_{|\beta|<k}2^{-j(n+|\beta|)}
 \left(\int x^\beta u_j(x)\,dx\right)\psi_\beta(2^{-j}\cdot).
\]
The moments and $L^2$ errors decay faster than any power of $2^{-j}$, so $v_0+\sum_{j\ge0}(v_{j+1}-v_j)$ gives the atomic expansion.

For $F$ write
\[
  J^sF_{N,y}=N^{\nu+s}\psi_N(N(\cdot-y)),\qquad
  \widehat\psi_N(\xi)=(N^{-2}+|\xi|^2)^{s/2}m(|\xi|)\widehat\phi(\xi).
\]
The $\psi_N$ are uniformly Schwartz with all moments zero, so \eqref{smoothmoment} at order zero and dilation give $O(N^{\nu+s-n/p})$.
For $G$ put
\[
 m_N(\lambda)=\lambda^{-2M}(N^{-2}+\lambda^2)^{s/2}m(\lambda),\qquad
 v_j=N^{s-2M}m_{N,j}(\sqrt H/N)h_{N,y},
\]
where $\widehat m_{N,j}$ are the smooth even dyadic pieces of $\widehat m_N$, supported on $|u|\le 2^{j+1}$, $j\ge0$. Uniform Schwartz bounds give
\[
 \|\lambda^{2l}m_{N,j}\|_\infty\lesssim\|\partial^{2l}\widehat m_{N,j}\|_1
 \lesssim_A 2^{-jA}\qquad(0\le l\le M,\quad A>d).
\]
By finite propagation and spectral calculus,
\[
 \supp H^l v_j\subset B(y,4\cdot2^j/N),\qquad
 \|H^l v_j\|_2\lesssim_A N^{s-2M+2l-1/2}2^{-jA}.
\]
Hence $\sum_jH^Mv_j=(1+H)^{s/2}G_{N,y}$ in $L^2$ with atomic
coefficients $O_A(N^{s-\sigma}2^{-j(A-d)})$ by \eqref{hpoperatoratom}.

For $W=F,G$, any ball $B=B(x_0,\ell)$ of Lemma~\ref{transferbands}
and bounded measurable $Y$, we have
\begin{equation}\label{hpcompare}
 D_B(W,N,y)=\sup_{t\in\Q,\ |t|<\ell}|\cos(t\sqrt H)W_{N,y}-\cos(tD)F_{N,y}|,
 \qquad \|D_B\|_{L^2(B\times Y)}\lesssim_{B,Y} N^{-1/4}.
\end{equation}
For $F$ take $\delta+\eps<1/4$ in \eqref{dy4}. For $G$, evenness gives
\[
 D_B(G,N,y)=\sup_{t\in\Q,\ |t|<\ell}
 \left|m(D_t/N)\big[(\cos(t\sqrt H)-\cos(tD))h_{N,y}\big]\right|.
\]
For the $\zeta$ part use Bernstein and \eqref{dy3} on comparable bands. For $1-\zeta$ use cosine contractivity, rapid kernel decay across $\ell$ and time Sobolev embedding. Thus
\[
 \|D_B(G,N,\cdot)\|_{L^2(B\times Y)}
 \lesssim_{B,Y,A}\big(N^{1/2}N^{-1/2+\eps}+N^{-A}\big)\|h_{N,0}\|_2.
\]

For $r=|x-y|$ in a compact subinterval of $(0,1)$, repeat the stationary phase calculation in \eqref{frontbad} without $J^{-s}$, with amplitude $m(u)\widehat\phi(ue_1)e^{icu}$ and prefactor $N^{\nu-n}$. Taking real parts gives, uniformly on this subinterval,
\begin{equation}\label{hpsphere}
 \big[\cos((r+c/N)D)F_{N,y}\big](x)
 =c_n r^{-\nu}\int_1^2u^\nu m(u)\widehat\phi(ue_1)
 \cos(cu+\pi\nu/2)\,du+O(N^{-1}).
\end{equation}
Take $c=0$ if $\cos(\pi\nu/2)\ne0$ and otherwise $c>0$ small, so the integral is nonzero.

Cover $\R^n$ by countably many such $B_i=B(x_i,\ell_i)$. List a countable base of bounded balls $Y_j$, repeating each infinitely often.
By averaging \eqref{hpcompare}, choose increasing dyadic $N_j\ge2^{j^2}$ and $y_j\in Y_j$ with
\[
 \sum_{i\le j,\,W=F,G}\|D_{B_i}(W,N_j,y_j)\|_{L^2(B_i)}^2<2^{-4j}.
\]
Thus $D_{B_i}(W,N_j,y_j)(x)\to0$ for a.e.\ $x\in B_i$.
For $0<T<\min(1,\ell_i)$, infinitely many $j$ satisfy $T/3<|x-y_j|<2T/3$.
By \eqref{hpsphere} and continuity of the free wave there are rational $t_j\in(0,T)$ along this subsequence with
\[
 |\Re U_{t_j}W_{N_j,y_j}(x)|=|\cos(t_j\sqrt H)W_{N_j,y_j}(x)|\ge c_T>0 .
\]
Since $\sum_j2^j N_j^{-1/2}<\infty$, Lemma~\ref{randseries} gives common $\theta_j\in[-1,1]$ for which both sums satisfy \eqref{bad}. We have
\[
 f_W=\sum_j2^j\theta_j W_{N_j,y_j}\quad(W=F,G),\qquad
 \sum_j2^{jp}N_j^{p(s-\sigma)}<\infty\quad(0\le s<\sigma).
\]
By \eqref{hpinputs} the $J^s$ and $(1+H)^{s/2}$ series converge in the respective Hardy spaces. Invert in $\cS'$ for $f_0=f_F$ and by \eqref{hprealize} for $f_H=f_G$, since $(1+H)^{-s/2}e^{-uH}$ recovers $e^{-uH}f_G$. Both maximal functions are infinite a.e., excluding weak type on every ball.\qed

\medskip
\noindent\hypertarget{hardyexamples}{}For the global estimate in the remark after Theorem~\ref{hpthm}, assume \eqref{base}, \eqref{gauss},
$\sup_z\|V\|_{L^{n/2}(B(z,1))}<\infty$, $0<p\le1$ and $s\ge\sigma$.
Choose $A>16$ with $cA^2\ge2$ in \eqref{gauss}. For a classical atom $a$ on $B(z,r)$ set $R=\max(1,r)$ and $f=J^{-s}a$. Lemma~\ref{energymax} and \eqref{atomembhp} yield
\[
 \|\mathcal M_V f\|_{L^p(B(z,AR))}\lesssim_A R^d\|\mathcal M_V f\|_2\lesssim_A 1.
\]
Taylor expansion of the Bessel kernel through order $k-1$, exponential derivative bounds and Cauchy--Schwarz on $B(z,2R)$ give
\[
 |f(x)|+|\nabla f(x)|\lesssim r^{k-b}e^{-c|x-z|}\quad (|x-z|\ge 2R),\qquad
 \|f\|_1+R^{-k}\||\cdot-z|^kf\|_1\lesssim R^{-b}.
\]

On $E_L=\{x:L\le |x-z|<2L\}$, $L=2^jAR$, $j\ge0$, let $w=\chi((\cdot-z)/L)f$ with
$\chi$ smooth, supported in $B(0,1/2)$ and one on $B(0,1/4)$.
The global version of \eqref{localenergyhp} and Cauchy--Schwarz give
\[
 \|\mathcal M_V(f-w)\|_{L^p(E_L)}\lesssim
 L^d\|f-w\|_{H^1}\lesssim L^de^{-cL}.
\]
Since $\operatorname{dist}(E_L,\supp w)\ge L/2$, \eqref{tailsigned} and \eqref{gauss} yield
\[
 \mathcal M_Vw(x)\lesssim R^{-b}\int_0^\infty
 e^{-cL^2/(8u)}u^{-(n+3)/2}\,du\lesssim R^{-b}L^{-n-1}.
\]
The majorant $C|x-z|^{-n-1}$ on $|x-z|\ge AR$ lies in $L^p$ for $p>n/(n+1)$ and weak $L^p$ at equality.
For $V=0$ the kernel in \eqref{tailsigned} is $-ic_nt(|x-y|^2-t^2)^{-(n+1)/2}$, with $j$th derivatives $O_j(L^{-n-1-j})$ on $|y-z|\le L/2$.
Since $\widehat f=\la\xi\ra^{-s}\widehat a$, the moments of $w$ about $z$ of orders $<k$ are exponentially small. Taylor expansion at $z$ gives
\[
 \mathcal M_0w\lesssim R^{k-b}L^{-n-1-k}+e^{-cL},\qquad
 \|\mathcal M_0w\|_{L^p(E_L)}\lesssim R^{-1}(R/L)^{k+1-b}.
\]

For an atomic expansion $g=\sum_j\lambda_ja_j$, absolute $L^2$
convergence at rational times gives
$\mathcal M_V J^{-s}g\le\sum_jv_j$ with
$v_j=|\lambda_j|\mathcal M_VJ^{-s}a_j$. Use $p$-subadditivity for
strong type. For $p=n/(n+1)<1$ use
\[
 |\{\textstyle\sum_jv_j>\lambda\}|
 \le\sum_j\left(|\{v_j>\lambda\}|+\lambda^{-1}
 \int_0^\lambda|\{v_j>u\}|\,du\right)
 \lesssim\lambda^{-p}\sum_j|\lambda_j|^p .
\]

For sharpness take radial $0\le V\in C_c^\infty(B_2)$ equal to one on $B_1$ and nonzero radial $0\le\phi\in C_c^\infty(B_1)$. For each $0<p\le n/(n+1)$ take $2m>b$. Then $f=\Delta^m\phi$ is real and \eqref{smoothmoment} gives $J^sf\in\mathcal H^p$ for all $s\ge0$.
Put $R_k=(H+k^2)^{-1}$ for $k>0$. On $|x|>4$ we have
\begin{equation}\label{hardyresolventtail}
 U_1f=-\frac{2i}{\pi}\int_0^\infty k\sinh(k)R_k f\,dk .
\end{equation}
Indeed, by finite propagation and spectral calculus on this region,
\[
 kR_kf=\int_3^\infty e^{-kv}\cos(v\sqrt H)f\,dv,\qquad
 \int_0^\infty e^{-kv}\sinh(k)\,dk=(v^2-1)^{-1}\quad(v\ge3).
\]
Apply $L^2$ Fubini and the formula preceding \eqref{farL2}.

Let $b_k$ solve $(H+k^2)b_k=0$ radially with $b_k(0)=1$, $b'_k(0)=0$.
Integrating $(r^{n-1}b'_k)'=r^{n-1}(V+k^2)b_k$ gives $b_k\ge1$,
$b'_k\ge0$ and uniform bounds at $2$ for $0<k\le1$. By exterior Dirichlet uniqueness $R_k f$ on $r>2$ is proportional to the decreasing free Green function
\[
 w_k(r)=\int_0^\infty(4\pi v)^{-n/2}e^{-k^2v-r^2/(4v)}\,dv .
\]
Green's identity at $2$ and $\Delta b_k=(1+k^2)b_k$ on $\supp\phi$ give
\[
 (R_k f)(r)=w_k(r)
 \frac{(1+k^2)^m\int_0^1\phi(\rho)b_k(\rho)\rho^{n-1}\,d\rho}
 {2^{n-1}(b'_kw_k-b_kw'_k)(2)}>0.
\]
By positivity restrict \eqref{hardyresolventtail} to $1/r\le k\le2/r$ by monotone truncation. For $r>4$,
\[
 w_k(r)\gtrsim\int_{r^2}^{2r^2}v^{-n/2}\,dv\gtrsim r^{2-n},\qquad
 w_k(2)+|w'_k(2)|\lesssim 1+\int_1^{r^2}v^{-n/2}\,dv
 \lesssim A_n(r),
\]
where $A_2(r)=\log r$ and $A_n(r)=1$ for $n>2$. Thus
\[
 |U_1f(x)|\gtrsim\frac{r^{2-n}}{A_n(r)}
 \int_{1/r}^{2/r} k^2\,dk\gtrsim \frac{r^{-n-1}}{A_n(r)}.
\]
On dyadic annuli this rules out weak $L^p$ for $p<n/(n+1)$ and strong $L^p$ at equality, even for $n=2$ since $\int_4^\infty dr/(r(\log r)^{2/3})=\infty$.

Next we construct a smooth $V\ge0$ for which $\mathcal M_VJ^{-s}$ fails to map $\mathcal H^p$ to weak $L^p$ for every $0<p\le1$, $s\ge0$, even on real Schwartz data.
On $(0,\pi)$ let $A=-d^2/dx^2+\beta$ with Dirichlet conditions. Choose $\beta>0$ outside the countable union of zero sets of nontrivial finite integer combinations of $\sqrt{k^2+\beta}$. None vanishes identically by the Vandermonde system in $k^2$ at infinity. Thus for every $N$,
\[
 \omega=(\sqrt{k^2+\beta})_{k=1}^N,\qquad
 \frac1T\int_0^T e^{i\tau m\cdot\omega}\,d\tau\to0
 \qquad(0\ne m\in\mathbb Z^N).
\]
Hence $\tau\omega$ is dense modulo $2\pi$ even for rational $\tau>0$ by continuity. For $K\ge2$, $\sigma_k=\pm1$ and $x\in I=[\pi/8,3\pi/8]$,
\[
 P_\sigma(x)=\frac4\pi\sum_{\substack{k\le K\\k\ {\rm odd}}}
 \frac{\sigma_k}k\sin(kx),\qquad
 \max_\sigma|P_\sigma(x)|\ge\frac4\pi
 \sum_{\substack{k\le K\\k\ {\rm odd}}}\frac{\sin^2(kx)}k
 \gtrsim\log K.
\]
Use partial summation and bounded odd sums of $\cos(2kx)$ on $I$. Since $1=(4/\pi)\sum_{k\ {\rm odd}}\sin(kx)/k$ with $L^2$ tail $O(N^{-1/2})$, approximate the cosines by $\sigma_k$ for $k\le K$ and zero for $K<k\le N$. For large $K$ choose $F_K=\{\tau_\sigma\}\subset\Q\cap(0,\infty)$ with
\[
 \begin{gathered}
 \sum_\sigma\|\cos(\tau_\sigma\sqrt A)1-P_\sigma\|_2^2<|I|/2,\\
 |\{x\in I:\max_{\tau\in F_K}|[\cos(\tau\sqrt A)1](x)|\ge c\log K\}|\ge |I|/2.
 \end{gathered}
\]
Take an integer $P>\max F_K$. On the line impose Dirichlet conditions at $x_j=j\pi/P$, $0\le j\le P$, with potential $P^2\beta$. The $P$ bounded intervals rescale to $P^2 A$, giving the same measure bound in $(0,\pi)$ at times $F_K/P$ for smooth compact data equal to one on $[-2,\pi+2]$. Approximate by
\[
 W_{K,L}(x)=P^2\beta+L^3\sum_{j=0}^P\eta(L(x-x_j)),
 \qquad 0\le\eta\in C_c^\infty((-1,1)),\quad\eta=1\text{ near }0 .
\]
If $u_L\rightharpoonup u$ in $L^2$ with bounded form energy, $H^1$ boundedness gives local uniform precompactness. Thus
\[
 \int\eta(y)|u_L(x_j+y/L)|^2\,dy=O(L^{-2})\quad\Longrightarrow\quad u(x_j)=0\quad(0\le j\le P).
\]
Lower semicontinuity and the smooth core off the nodes give form convergence. Minimization and spectral cutoff as in Lemma~\ref{formprop} give strong cosine convergence. As $F_K$ is finite, some $L(K)$ retains the bound up to constants on measure $\ge|I|/4$.

Put $Q=(-2,\pi+2)\times B_{\R^{n-1}}(0,3)$ and $z_K=20Ke_1$. Choose $0\le\chi\in C_c^\infty$ equal to one on $Q$ with disjoint translates at $z_K$. For an integer $m>b$ let
\[
 V(x)=\sum_{K\ge K_0}\chi(x-z_K)W_{K,L(K)}(x_1-20K),\qquad
 f=\partial_1^m(x_1^m\chi/m!),\quad f_K=f(\cdot-z_K).
\]
On $z_K+((0,\pi)\times B_{\R^{n-1}}(0,1))$ for $|t|\le1$, $\cos(t\sqrt H)f_K$ agrees with the translated one-dimensional solution extended constantly in transverse variables by uniqueness on backward cones in $z_K+Q$. Taking real parts and applying \eqref{smoothmoment} gives
\[
 \|\mathcal M_V f_K\|_{L^{p,\infty}}\gtrsim_p\log K,\qquad
 \|J^sf_K\|_{\mathcal H^p}=\|J^sf\|_{\mathcal H^p}<\infty .
\]

Finally put $L(r)=\log(e/r)$ and $V(y)=\ind_{\{0<|y|<1\}}|y|^{-2}L(|y|)^{-3}\in L^{n/2}$ since $3n/2>1$. For $0<p<1$ and $s>0$ we show
\[
 \sup_a\|M_sa\|_{L^{p,\infty}(E)}=\infty,\qquad E=\{x:2<|x|<3\},
\]
over smooth real classical $(p,2)$ atoms. This excludes $\mathcal M_VM_s:\mathcal H^p\to L^{p,\infty}(E)$ already at $t=0$. For the free heat kernel $q_u$ we have
\begin{equation}\label{mismatchheat}
 q_u(x-y)/2\le p_u^H(x,y)\le q_u(x-y)\qquad(0<u\le u_0)
\end{equation}
for small $u_0$. Indeed for $0<v<1/4$,
\[
 \|q_v*V\|_\infty
 \lesssim v^{-n/2}\int_0^{\sqrt v} r^{n-3}L(r)^{-3}\,dr+
 \sup_{|y|\ge\sqrt v}V(y)\lesssim v^{-1}L(\sqrt v)^{-2}.
\]
Here we used $r^{n-2}\le v^{(n-2)/2}$ inside the integral. For $H_j=-\Delta+\min(V,j)$, Duhamel's formula, heat domination and completion of squares give
\[
 0\le1-\frac{p_u^{H_j}(x,y)}{q_u(x-y)}
 \le\int_0^u\|q_{v(u-v)/u}*V\|_\infty\,dv
 \lesssim L(\sqrt u)^{-1}
\]
by symmetry about $u/2$. The kernels decrease to $p_u^H$ by monotone
form convergence, since $C_c^\infty$ is dense in $H^1\cap L^2(V\,dx)$
by spatial cutoff, truncation in value and mollification.

With $w(u)=e^{-u}u^{s/2-1}/\Gamma(s/2)$ define on $E\times B(0,1/2)$
\[
 (K_s,R_s)(x,y)=\int_0^\infty(w,w')(u)p_u^H(x,y)\,du,\qquad
 (-\Delta_y+V)K_s=R_s .
\]
Here $K_s$ represents $M_s$. By separation and heat domination $K_s+|R_s|\le C_s$, while \eqref{mismatchheat} on $[u_0/2,u_0]$ gives $K_s\ge c_s>0$.
For the identity test both variables for $H_j$ and integrate $e^{-uH_j}H_j=-\partial_u e^{-uH_j}$ by parts.
Separation kills boundary terms and domination with $V\in L^1$ allows passage to the limit. A countable dense set of $y$-tests suffices for a.e.\ $x$.

The spherical means $k_x,b_x$ of $K_s,R_s$ in $y$ satisfy $(r^{n-1}k_x')'=r^{n-1}(Vk_x-b_x)$.
The right side is integrable at zero, where the flux must vanish by boundedness of $k_x$ (even for $n=2$, by logarithmic divergence). Thus
\[
 rk_x'(r)=r^{2-n}\int_0^r v^{n-3}L(v)^{-3}k_x(v)\,dv+O_s(r^2),
 \qquad D(r)=r^{2-n}\int_0^r v^{n-3}L(v)^{-3}\,dv .
\]
By direct integration for $n=2$ and l'H\^opital for $n>2$,
\[
 D(r)\sim
 \begin{cases}
 L(r)^{-2}/2,& n=2,\\
 L(r)^{-3}/(n-2),& n>2,
 \end{cases}
 \qquad
 \int_0^{1/2} D(r)\,\frac{dr}{r}<\infty .
\]
Thus $k_x(r)\to k_x(0)\ge c_s$ uniformly off a null set. Substitution gives $rk_x'(r)=k_x(0)D(r)+o(D(r))$ uniformly, whence
\[
 k_x(r\rho)-k_x(r)=k_x(0)D(r)\log\rho+o(D(r))\qquad(1/2\le\rho\le1)
\]
since $D(r\rho)/D(r)\to1$ uniformly there.

Choose real radial $a\in C_c^\infty(\{1/2<|z|<1\})$ with $\|a\|_2\le1$,
moments zero through degree $k-1$ and $I=\int a(z)\log|z|\,dz\ne0$.
This is possible since $\log|z|$ lies outside the span of the spherical
means of these monomials. For the atoms $a_r=r^{-n/p}a(\cdot/r)$,
\[
 M_sa_r(x)=r^{-b}\int a(z)(k_x(r|z|)-k_x(r))\,dz
 =r^{-b}D(r)(k_x(0)I+o(1)).
\]
Hence the weak norm is $\gtrsim |E|^{1/p}r^{-b}D(r)\to\infty$. Time zero suffices, or use a positive rational subsequence by $L^2$ continuity.

\section*{Declaration of AI use}
OpenAI Codex (GPT-6) assisted with mathematical computations, proof
development and checking, and the drafting and editing of the manuscript.

\section*{Acknowledgments}
J.~Chen and D.~Fan were partially supported by the National Key R\&D Program of China under Grant No.~2022YFA1005703.
Additional support was provided by the National Natural Science Foundation of China under Grant No.~12571109 (J.~Chen and D.~Fan) and Grant No.~12371105 (D.~Fan).

\end{document}